\documentclass[11pt]{amsart}
\usepackage[T1]{fontenc}
\usepackage{palatino}
\usepackage{float}
\usepackage{xcolor}
\usepackage{cite}

\usepackage[all]{xy}                        %
\CompileMatrices                            % Faster
\UseTips                                    % Use
\usepackage{tikz-cd}
\input xypic
\usepackage[bookmarks=true]{hyperref}       % Hyperref

\usepackage{marginnote}
\usepackage[normalem]{ulem}

\usepackage{amssymb,latexsym,amsmath,amscd}
\usepackage{mathrsfs}
\usepackage{mathtools}
\usepackage{commath}
\usepackage{xspace}
\usepackage{enumerate}
\usepackage{graphicx}
\usepackage{overpic}
\usepackage{vmargin}
\usepackage{todonotes}
\usepackage{quiver}

\usepackage{dcpic,pictexwd}
\usepackage{tcolorbox}
\usepackage{subcaption}

\DeclareMathOperator{\mo}{\mathcal{O}}
\DeclareMathOperator{\Spec}{\mathrm{Spec}}

\newcommand{\ananyo}[1]{{\color{red} \sf Ananyo: [#1]}}

\newcommand{\mb}[1]{\mathbb{#1}}
\newcommand{\mc}[1]{\mathcal{#1}}
\newcommand{\mr}[1]{\mathrm{#1}}
\newcommand{\ov}[1]{\overline{#1}}
\newcommand{\wt}[1]{\widetilde{#1}}

\theoremstyle{plain}
\newtheorem{theorem}{Theorem}[section]
\newtheorem*{theorem*}{Theorem}
\newtheorem{proposition}[theorem]{Proposition}
\newtheorem{corollary}[theorem]{Corollary}
\newtheorem{lemma}[theorem]{Lemma}

\theoremstyle{definition}
\newtheorem{definition}[theorem]{Definition}

\newtheorem{notation}[theorem]{Notation}
\newtheorem{assumpnote}[theorem]{Notations and Assumptions}

\newtheorem{remark}[theorem]{Remark}
\newtheorem{example}[theorem]{Example}

\newcommand{\C}{\mathbb{C}}
\newcommand{\R}{\mathbb{R}}

\newcommand{\Z}{\mathbb{Z}}

\newcommand{\A}{\mathbb{A}}
\newcommand{\p}{\mathbb{P}}

\newcommand{\f}[1]{\mathbf{#1}}

\let\oldtocsubsection=\tocsubsection
\renewcommand{\tocsubsection}[2]{\hskip15pt\oldtocsubsection{#1}{#2}}

\begin{document}
\parskip1pt

%\begin{comment}
\author[A. Dan]{Ananyo Dan}
\address{CUNEF Universidad, Departamento de Mátematicas, Madrid, Spain}
\email{dan.ananyo@cunef.edu}

\author[M. L\'avi\v{c}ka]{Miroslav Lávička}
\address{Department of Mathematics, Faculty of Applied Sciences, University of West Bohemia in Pilsen, 	Univerzitn\'i 8, 301 00 Plze\v{n}, Czech Republic}
\email{lavicka@kma.zcu.cz}

\author[J. R. Sendra]{Juan Rafael Sendra}
\address{CUNEF Universidad, Departamento de Mátematicas, Madrid, Spain}
\email{jrafael.sendra@cunef.edu}
\author[J. Vr\v{s}ek]{Jan Vr\v{s}ek}
\address{Department of Mathematics, Faculty of Applied Sciences, University of West Bohemia in Pilsen, 	Univerzitn\'i 8, 301 00 Plze\v{n}, Czech Republic}
\email{vrsekjan@kma.zcu.cz}

%\end{comment}

%\thanks{{\it The authors were partially supported as follows:}\\
%\indent AA was partially supported by PRIN 2022MWPMAB - ``Interactions between Geometric Structures and Function Theories'' and by GNSAGA of INdAM.\\
%  \indent HPS by @@\\
%  \indent JV by @@\\
%  \indent ZS by @@}

\date{\today}

\title[Rationality criteria and Parametrizations of Swung Surfaces]{Rationality criteria and Parametrizations of Swung Surfaces}

% siamart: \begin{MSCcodes} 14E08, 14Q10, 14J26, 14E20, 14B05, 65D17 \end{MSCcodes}


\begin{abstract}
 A swung surface is generated by two plane algebraic curves, a profile and a trajectory, just as a surface of revolution is generated by a profile and a circle. Swung surfaces are common in geometric modeling, where exact representation and computation require rational parametrizations.
  We study when a swung surface is rational and, in the affirmative case, how to compute a rational parametrization from its generating curves. This implies to  analyze the birationality of the natural map defined from the product of the two generating curves onto the swung surface. We show that this happens precisely when the profile and the trajectory have compatible cyclic symmetries, a phenomenon that is common in design practice. Moreover, the surface is birational to a quotient of the product of its generating curves. When the quotient curves are rational, which is necessary for the surface to be rational, it is birational to an explicit cyclic cover of a product of two projective lines. Rationality is then directly connected to the branching data of the two curves. If one of them has at most two branch points, the surface is rational, even when the other generating curve has positive genus, and we give an explicit parametrization. Based on cyclic quotient singularities and the extension of pluricanonical forms, we show that if both have at least four branch points, the surface is not rational. When one curve has exactly three branch points, both behaviors occur, and we parametrize an explicit family of rational examples.
\end{abstract}

\maketitle
\setcounter{tocdepth}{1} % Show sections
%\setcounter{tocdepth}{2} % + subsections
%\setcounter{tocdepth}{3} % + subsubsections
%\setcounter{tocdepth}{4} % + paragraphs
%\setcounter{tocdepth}{5} % + subparagraphs
%\tableofcontents

\section{Introduction}\label{sec:introduction}

 Swung surfaces are one of the classical ways of building a surface from planar cross-sections. More precisely, a planar \emph{profile} curve $P$ is rotated around an axis and, at the same time, scaled according to a planar \emph{trajectory} curve $T$. Algebraically, a swung surface $S$ is the Zariski closure of the image of the product $P\times T$   under the map
\[
\sigma\colon \A^2\times\A^2\to\A^3,\qquad \sigma\bigl([x_1,x_2],[y_1,y_2]\bigr)=[x_1y_1,\,x_1y_2,\,x_2]
\]
(Definition~\ref{def:swung}). In particular, if $(p_1(s),p_2(s))$ and $(q_1(t),q_2(t))$ are rational parametrizations of $P$ and $T$, then $(p_1q_1,\,p_1q_2,\,p_2)$ is a rational parametrization of $S$.

The construction was introduced in computer-aided design by Woodward~\cite{Woodward1986}, belongs to the standard NURBS toolkit~\cite{PieglTiller1997}, and has been used in physics-based shape design and in cross-sectional design~\cite{QinTerzopoulos1995,ZhaoZhouLowtherShene1999}. Observe that when the trajectory is a circle  one recovers the surfaces of revolution. Rational parametrizations are the natural format for these surfaces in applications. NURBS are rational and in isogeometric analysis the same rational parametrization is used directly for numerical simulation~\cite{HughesCottrellBazilevs2005}. 
Therefore, rational swung surfaces naturally fit into these pipelines without the need for approximation. 
  Many geometric computations also rely on having both representations of a surface. The implicit equation of a swung surface can be computed by elimination from those of $P$ and $T$. Conversely, when no rational parametrization exists, knowing this
in advance informs the designer that alternative approaches must
be considered, such as radical parametrizations
\cite{SendraSevilla2013,SendraArranzSendraSendra2026},
which provide exact representations, or approximate representations,
for instance piecewise rational ones.

These considerations motivate a closer examination of the rationality of swung surfaces. More precisely, this paper addresses the following problem.

\par\smallskip
{\leftskip=1.5em \rightskip=1.5em
\noindent\emph{Given $P$ and $T$, decide whether $S$ is
rational and, in the affirmative case, compute a rational
parametrization from the generating data.}\par}
\smallskip

\begin{figure}[tbh]
    \begin{center}
        \begin{overpic}[height=0.2\textheight]{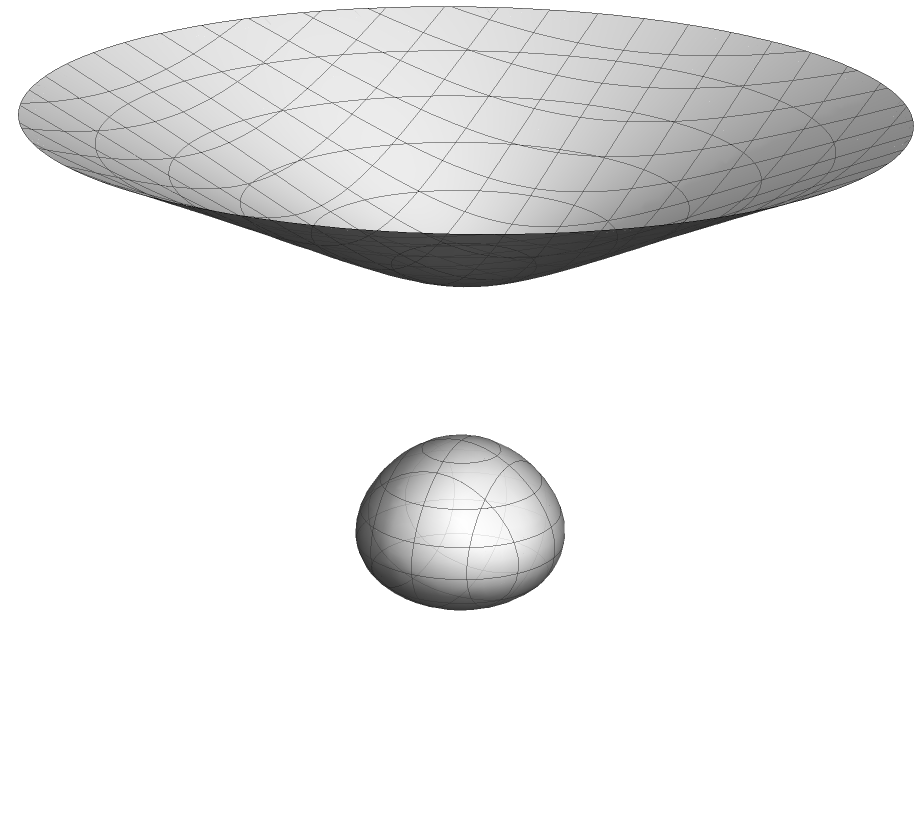}
            \put(10,80){$S_1$}            
        \end{overpic}
        \hspace{6ex}
        \begin{overpic}[height=0.2\textheight]{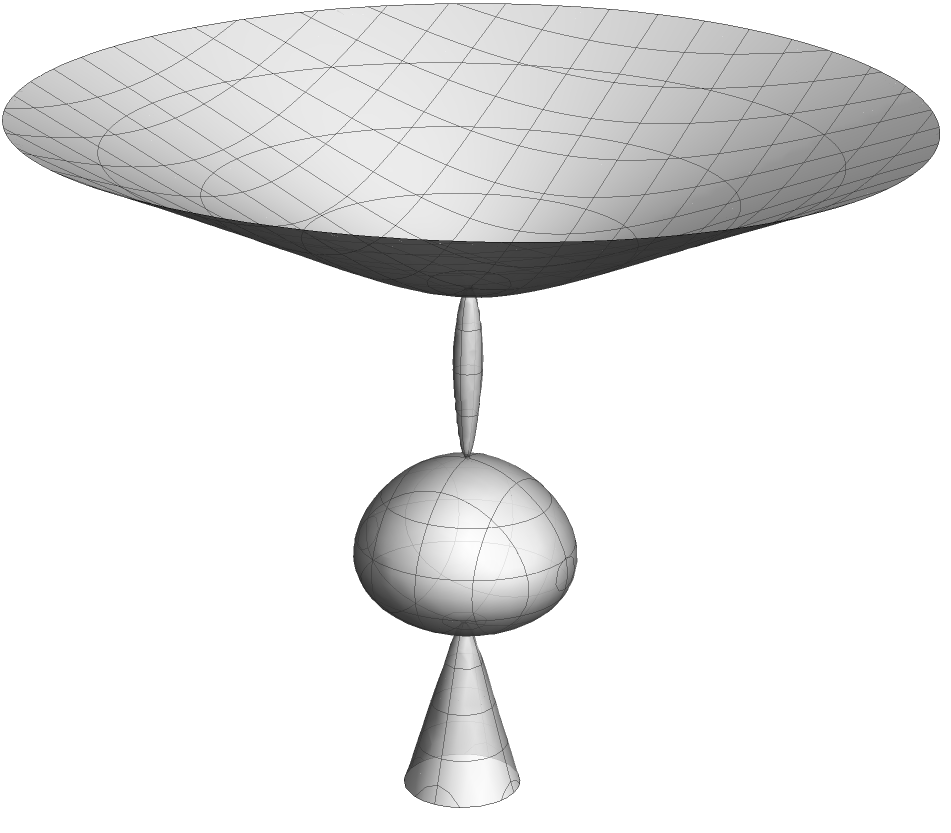}
            \put(10,80){$S_2$}
        \end{overpic}

        \caption{\emph{Left:} The surface of revolution $\sigma(P\times T_1$. \emph{Right:} The swung surface $\sigma(P\times T_2)$ looks like a surface of revolution plus an extra component.}
        \label{fig:swungs S1 and S2}
    \end{center}
\end{figure}

 One might expect that $S$ is rational if and only if $P$ and $T$ are rational. The right-to-left implication is true (Lemma~\ref{lem: P T rational implies S rational and birational case}), but the converse fails. There are rational swung surfaces whose trajectory has positive genus 
 (\S ~\ref{subsec:two-branch}). The same mechanism has a visible effect on real pictures. Fig.~\ref{fig:swungs S1 and S2} shows an irreducible swung surface with a real component swept by non-real points of the generating curves.

Both phenomena can be explained by the same underlying
symmetry. More precisely, the restriction of $\sigma$
to $P\times T$ is not birational if and only if the
trajectory is invariant under
$[y_1,y_2]\mapsto[\zeta y_1,\zeta y_2]$
and the profile is invariant under
$[x_1,x_2]\mapsto[\zeta^{-1}x_1,x_2]$,
where $\zeta$ is a primitive $n$-th root of unity
(Theorem~\ref{thm:birational}).
The only case involving real symmetries occurs when
$n=2$, corresponding to an axially symmetric profile
and a centrally symmetric trajectory
(Remark~\ref{rem:real-symmetries}).
This configuration is particularly relevant in
geometric design, where such symmetries arise frequently.
In the special case of surfaces of revolution, it also
explains why rationality and polynomiality are
determined by the ``squared'' profile curve, as
established in~\cite{VrLa15,BLSV2025}.
Thus, rather than being an exceptional situation,
the non-birational case plays a central role in
practical applications.

Our first result is a structural reduction. Let $n$ be the largest order of a compatible symmetry, and let $P_{red}=P/\Z_n$ and $T_{red}=T/\Z_n$ be the \emph{reduced} profile and trajectory. Then $S$ is birational to the quotient $(P\times T)/\Z_n$ under the diagonal action (Lemma~\ref{lem:quotient}), and $S/\Z_n$ is birational to $P_{red}\times T_{red}$ (Theorem~\ref{thm:map sigma red}). In particular, the rationality of $P_{red}$ and $T_{red}$ is a necessary condition for the rationality of $S$ (Corollary~\ref{cor:necessary condition}). When this condition holds, rational parametrizations of the reduced curves determine univariate polynomials $p(s)$ and $q(t)$, all of whose roots have multiplicity at most $n-1$, such that
$
S$ is related to the surface $ \{w^n = p(s)\,q(t) \}$ 
by an explicit birational map (Lemma~\ref{lem:Tower}, Theorem~\ref{thm:tower of swung}). In this way, the rationality of a surface generated by two plane curves is   reduced to a question  about the branching data of the cyclic covers $P\to P_{red}$ and $T\to T_{red}$.

 Our second main
result characterizes the rationality of $S$ in terms of
these numbers, as illustrated in
Fig.~\ref{fig:topography}. More precisely, we obtain
the following classification. 
Let $S$ be a swung surface with a compatible symmetry
of order $n\ge 2$ and rational reduced curves, and let $\ell_1$ and $\ell_2$ denote the numbers of branch
points of the two covers, respectively.
\begin{enumerate}
\item If $\min(\ell_1,\ell_2)\le 2$, then $S$ is rational.
Moreover, a rational parametrization can be explicitly
constructed from parametrizations of $P_{\mathrm{red}}$
and $T_{\mathrm{red}}$, a M\"obius transformation, and
a B\'ezout identity. % $\alpha a+\beta n=1$.
Remarkably, no restriction is imposed on the genus
of the other generating curve, which may be arbitrarily
large (\S~\ref{subsec:two-branch} and
Theorem~\ref{thm:rational-two-branch}).

\item If $\ell_1,\ell_2\ge 4$, then $S$ is not rational.
In fact, the second plurigenus of a smooth model
of $S$ is bounded below by
$(\ell_1-3)(\ell_2-3)$
(Theorem~\ref{thm:nonrational}).

\item If $\min(\ell_1,\ell_2)=3$, both rational and
non-rational swung surfaces may occur.
In particular, we exhibit a family of rational
surfaces with $\ell_1=\ell_2=3$ and provide
explicit rational parametrizations
(\S~\ref{subsec:three-branch}
and \S~\ref{subsec:boundary}).
\end{enumerate}

Superquadrics provide a natural setting in which to
illustrate our rationality criteria. Introduced in
computer graphics by Barr~\cite{Barr1981}, and widely
used as modeling primitives in computer graphics,
computer vision, and robotics, they are constructed
through the spherical product of two plane curves,
which is precisely the swung construction.

Consider the superellipse $y_1^4+y_2^4=1$ as the
trajectory. This curve has genus $3$ and admits a
compatible symmetry of order $4$, corresponding to
$\zeta=i$. Choosing the profile $x_2=x_1^4$, we
obtain the swung surface $z=x^4+y^4$, which is
rational despite the positive genus of its trajectory.
This illustrates statement~(1), since the profile
cover has only $\ell_1=2$ branch points. On the other hand, taking the profile
$x_1^4+x_2^4=1$ yields the superellipsoid
$x^4+y^4+z^4=1$. In this case, both covers have
four branch points, and statement~(2) implies
that the resulting surface is not rational.
Indeed, its projective closure is a smooth quartic
surface, hence a K3 surface. Thus, the same trajectory can give rise to either
a rational or a non-rational swung surface,
depending on the branching structure of the
profile, as predicted by our criteria.

Our results provide the basis for a procedure that, given
implicit equations of $P$ and $T$, either constructs a
rational parametrization of $S$ or certifies its
non-rationality, except for the boundary cases in which
one of the covers has exactly three branch points.
The procedure relies on explicit computations involving
the generating curves. The order $n$ of the symmetry
can be determined from the degrees of the nonzero
homogeneous components of the trajectory
(Lemma~\ref{lem:lines}) and from the exponents of $x_1$
appearing in the equation of the profile. The reduced
curves are obtained through explicit monomial maps
(Example~\ref{ex:Pred and Tred}) and can then
be parametrized using standard algorithms for rational
curves~\cite{SendraWinklerPerezDiaz2008}.
Finally, the branching numbers $\ell_1$ and $\ell_2$
are determined by the multiplicities of the roots of
$p$ and $q$, considered modulo $n$.

The methods underlying our results combine constructive
techniques with tools from birational geometry.
The rationality results are constructive and essentially
rely on the arithmetic of exponents, whereas the
non-rationality results require a more geometric
approach based on birational invariants. By
Castelnuovo's rationality criterion, a smooth
projective surface is rational if and only if its
irregularity and second plurigenus vanish.
Since the irregularity vanishes in our setting,
non-rationality must be detected through bicanonical
forms. More precisely, we consider the quotient
$X=(C\times D)/\Z_n$, where $C$ and $D$ are smooth
models of the corresponding cyclic covers.
This quotient is a normal surface with cyclic
quotient singularities, whose types are determined
explicitly from the branching data
(Proposition~\ref{prop:sing}).
Using toric resolutions of these singularities,
we establish a criterion for invariant pluricanonical
forms on $C\times D$ to extend across the exceptional
divisors (Proposition~\ref{prop:extend}).
Together with the eigenspace decomposition of
pluricanonical forms and the Chevalley--Weil formula
(Theorem~\ref{thm:cw}), this allows us to construct
sufficiently many bicanonical forms on a resolution
when $\ell_1,\ell_2\ge 4$, thereby proving
non-rationality. Thus, our approach not only provides
explicit parametrizations when they exist, but also
identifies geometric obstructions to their existence.

Our work lies at the intersection of two lines of
research. From the viewpoint of geometric modeling,
implicitization methods based on $\mu$-bases have
been developed for surfaces of
revolution~\cite{ShiGoldman2012} and for rational
surfaces admitting a pair of orthogonal directrices,
a class that includes rational swung
surfaces~\cite{ShiWangGoldman2012}.
Real reparametrization of swung surfaces was
investigated in~\cite{AndradasRecioSendraTaberaVillarino2014},
while their relationship with tubular surfaces,
together with recognition algorithms, was studied
in~\cite{RecioSendraTaberaVillarino2016}.
These contributions focus on the representation,
reparametrization, and recognition of rational swung
surfaces. In contrast, our work addresses the
rationality problem for swung surfaces generated by
arbitrary algebraic curves, without assuming that
the generating curves are rational.
Although general algorithms for rationally
parametrizing algebraic surfaces are
available~\cite{Schicho1998}, they do not take
advantage of the particular structure of swung
surfaces or provide rationality criteria directly
in terms of their generating curves.

From the viewpoint of algebraic geometry, our
approach is closely related to the theory of
quotients $(C\times D)/G$ of products of curves
by finite groups acting diagonally. Such surfaces,
commonly referred to as product-quotient surfaces
or isotrivially fibred surfaces, have been
extensively investigated
\cite{Serrano1996,Catanese2000,BCGP2012}.
A substantial part of this literature concerns
surfaces of general type, particularly those with
$p_g=0$, including computer-assisted
classifications~\cite{BauerPignatelli2012,BauerPignatelli2016}.
The surfaces considered here fit naturally into
this framework, with a cyclic group action arising
from the geometry of the swung construction.
However, our emphasis is on rationality rather
than surfaces of general type, with the additional
goal of obtaining explicit rational parametrizations
whenever possible. For the theory of cyclic covers,
we refer to~\cite{esnault1992,barth1984}.

Throughout the paper, we work over $\C$.
The corresponding problem over $\R$, which is
particularly relevant in computer-aided geometric
design, involves additional difficulties,
especially when the map $\sigma$ is not birational
(Remark~\ref{rem:reals}).  A first approach toward to this can be using the analysis of ultraquadrics associated to the complex parametrization \cite{AndradasRecioSendraTabera2009,  AndradasRecioSendraTaberaVillarino2014}. Nevertheless, real rationality
 lies beyond the scope of the present work.

 The paper is organized as follows.
In \S~2, we introduce swung surfaces and their basic properties.
In \S~3, we study the birationality of the swung construction
and reduce the rationality problem to cyclic covers.
In \S~4, we establish rationality criteria and construct
explicit rational parametrizations.
Finally, in \S~5, we use techniques from algebraic geometry
to prove non-rationality results and analyze the boundary cases.

%-------------------------------------------------------------------------
\section{Geometry of swung surfaces}\label{sec:geometry}
%-------------------------------------------------------------------------

Let $P$ be an affine curve in $\A^2$ with the coordinates $\f x= [x_1,x_2]$ and $T$ be an affine curve in $\A^2$ with coordinates $\f y =[y_1,y_2]$.  The curve $P$ will be called the \emph{profile} and $T$ the \emph{trajectory}.

\begin{definition}\label{def:swung}
	A \emph{swung} surface $S$ generated by a \emph{profile} curve $P$ and a \emph{trajectory} curve $T$ is defined to be a Zariski closure of
	\begin{equation}
		\sigma: P\times T\to S\subset \A^3,\qquad \sigma\left([x_1,x_2],[y_1,y_2]\right) =  [y_1x_1,y_2x_1,x_2]=[x,y,z].
	\end{equation}
\end{definition}	

%\begin{definition}\label{def:swung}
%	Let us consider a mapping 
%	\begin{equation}
%		\sigma: \A^2\times\A^2\rightarrow \A^3,\qquad \sigma\left([x_1,x_2],[y_1,y_2]\right) =  [y_1x_1,y_2x_1,x_2]=[x,y,z].
%	\end{equation}
%	A \emph{swung} surface generated by a \emph{profile} curve $P\subset\A^2$ and a \emph{trajectory} curve $T\subset\A^2$ is defined to be a Zariski closure of $\sigma(P\times T)$.
%\end{definition}	

\begin{remark}
   If the curves $P$ and $T$ were reducible then the swung surface is the union of images of irreducible components of the generating curves.  Hence we may assume without loss of generality that $P$ and $T$  are irreducible curves and so is the surface $S$.
   %the profile and trajectory curve are irreducible and so is the surface $S$.
\end{remark}

\begin{remark}
	  If one of the generating curves is a straight line, then the swung surface $S$ is relatively simple. First, assume $P$ to be a line. The kind of surface depends on the position of~$P$ with respect to the  $x_2$--axis.  If they are parallel, then the surface is a cylinder over the trajectory curve. Otherwise, $S$ becomes a cone over $T$.  If $T$ is a line, then the type of $S$ is distinguished by the position of $T$ with respect to the point $[0,0]$. If $T$ passes through this point, then $S$ is a plane. If not, then it is a cylinder over the~profile curve. All these surfaces are easy to handle, but they behave irregularly in some situations. Therefore, in order to ensure the formulation of theorems without further special conditions, we assume that neither $P$ nor $T$ are lines.
\end{remark}

\begin{example}
    Let the profile curve $P$ be the curve $\mb{V}(x_1^2 - (x_2^2 - 1) x_2)$, and the trajectory $T_1$ be the~circle $T=\mb{V}(y_1^2+y_2^2-1)$.  The swung surface $S_1$, given by the equation $x^2+y^2-z^3+z=0$, is a surface of revolution. Its axis coincides with the $z$-axis, and $P$ is its profile or meridian curve. See Fig. ... for illustration. 
\end{example}

\begin{example}
   Consider the swung surface generated by the same profile $P$ as above and the~trajectory curve $T_2=\mb{V}(2500 y_1^4+5000 y_1^2 y_2^2-2600 y_1^2+2500 y_2^4-2400 y_2^2-49)$. Although it is a quartic curve, its real part is very similar to that of the~circle. Thus, it is natural to expect the real part of the swung surface $S_2=\mb{V}(2500 x^4 + 5000 x^2 y^2 + 2500 y^4 + 2600 x^2 z + 2400 y^2 z - 
 49 z^2 - 2600 x^2 z^3 - 2400 y^2 z^3 + 98 z^4 - 49 z^6)$ to be similar to that of the~surface of revolution -- possibly  slightly distorted in some directions. That is only half true. Part of the real surface does indeed look as though it were created by rotating a profile curve about an axis. However, it contains a~second -- unexpected part.  It should be noted 
 that the~surface is irreducible and thus these two parts cannot be separated.
\end{example}

\begin{figure}[tbh]
    \begin{center}
        \begin{overpic}[height=0.2\textheight]{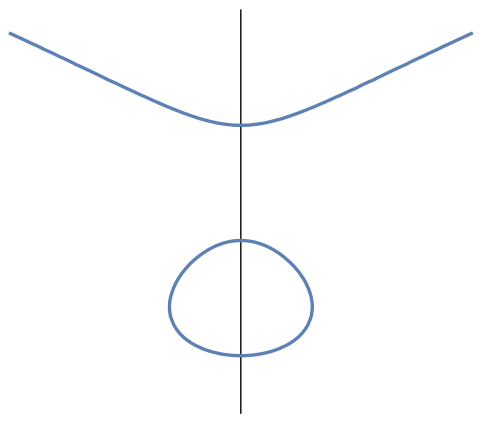}
          %  \put(10,80){$P$}            
        \end{overpic}
        \hspace{6ex}
        \begin{overpic}[height=0.2\textheight]{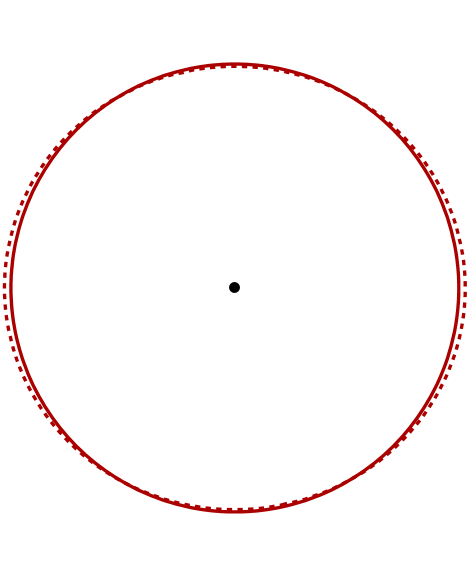}
           % \put(10,80){$T_1$}
           %  \put(10,80){$T_2$}
          
        \end{overpic}
        \hspace{6ex}

        \caption{\emph{Left:} profile curve $P$ \emph{Right:} Trajectories $T_1$ (full) and $T_2$ (dashed)}
        \label{fig:generators T12 and P}
    \end{center}
\end{figure}

We note that the unexpectedness  of the component comes from the fact that it is not generated by the~real parts of the curves $P$ and $T$.  Hence, it appears if only if the difference between $\sigma\left(P\times T\right)(\R)$ and $\sigma\left(P(\R)\times T(\R)\right)$ has a~real dimension two. This can happen only if the map $\sigma: P\times T\to S$ is not birational.   If a real point of the surface can be written as $\sigma(\f p,\f q)$ where at least one of $\f p$ and $\f q$ is not real, then it holds
    \[
    \sigma(\f p,\f q)=\overline{\sigma(\f p,\f q)}=\sigma(\overline{\f p },\overline{\f q}).   
    \]
Therefore, two pairs $(\f p,\f q)$ and $(\overline{\f p },\overline{\f q})$ are taken to the same point via $\sigma$. If there is a~real two-dimensional set of such points, the map cannot be birational.  In the next section, we will see that the breaking of birationality is caused by the existence of certain symmetries of the input curves. Since the symmetries appear very often in applied geometry, it is necessary to understand swung surfaces for which the map $P\times T\to S$ is $n$-fold cover.

%-------------------------------------------------------------------------
\section{Swung surfaces as product -- quotient surfaces}\label{sec:swung-prod}
%-------------------------------------------------------------------------

In this section, we will relate a swung surface $S$ to the product $P\times T$ of two generating curves. This will be the key to the study of the~rationality of these surfaces. We may start with an easy observation.

\begin{lemma}\label{lem: P T rational implies S rational and birational case}
	If $P$  and $T$ are both rational curves, then  the~surface $S$ is also rational. In addition, if the map $
	\sigma:P\times T\rightarrow S$ is birational, then $S$ is rational if and only if both curves are rational.	
\end{lemma}

\begin{proof}
    The first part is obvious. In a~birational case, there is a rational map $\sigma^{-1}:S\dashrightarrow P\times T$ and the rationality of $S$ implies the rationality of the product $P\times T$. But the product is rational if and only if both curves were rational.  To prove this, it suffices to realize that on the~rational surface $P\times T$ there  exists a rational curve $C$ that dominates the curve $P$ in the projection $C\subset P\times T\to P$ and therefore $P$ is rational. The same argument can be used for a curve $T$.
\end{proof}

\begin{remark}\label{rem:reals}
    Let us emphasize that rationality is guaranteed over the algebraically closed field $\C$ only.  If $\sigma$ is not birational, then the the rationality of $P$ and $T$ guarantees only unirationality of the real surface $S(\R)$.
\end{remark}

We may see that the question of the~rationality of  $S$ is non-trivial only in the cases where the map $\sigma$ fails to be birational. Thus, we will start by identifying  these cases. We will see that they are closely related to the symmetries of the profile and trajectory
curves. Hence, we will prove the following result first.

\begin{lemma}\label{lem:lines}
	Let $C\subset\A^2$ be an algebraic curve invariant under scaling $[x,y]\mapsto[\zeta x,\zeta y]$.  Then $C$ is either a~union of lines passing through $[0,0]$ or $\zeta^n=1$.
\end{lemma}

\begin{proof}\label{lem:symmetry}
	If $C$ is the~union of lines, then the statement is clear. Otherwise, the defining equation $f$ of $C$ can be written as  $f=\sum_{i=0}^df_i$, where $f_i$ are homogeneous of degree $i$ and there exist at least two indices $i_1$ and $i_2$ such that $f_{i_1},f_{i_2}\neq 0$.  The curve is invariant under the scaling if and only if $	f(\zeta x,\zeta y)=\lambda f(x,y)$ for some $\lambda\neq0$. Looking at homogeneous parts, this gives conditions $\zeta^i f_i = \lambda f_i$ for $i=0,\ldots,d$, which proves the lemma.
\end{proof}

\begin{theorem}\label{thm:birational}
	The map $\sigma:P\times T\rightarrow S$ is a birational morphism unless the trajectory curve $T$ possesses a symmetry $c_n:[y_1,y_2]\mapsto [\zeta y_1,\zeta y_2]$ where $\zeta\in\C$ is a~primitive $n$-th root of unity, and the profile curve $P$ is invariant under a~map  $b_n:[x_1,x_2]\mapsto[\zeta^{-1} x_1,x_2]$ for the same $\zeta$. In addition, if $n$ is the~largest such integer, then $\sigma:P\times T\to S$ is a $n$-fold cover of the surface $S$. 
\end{theorem}

\begin{proof}
	If a pair of points $(\f p,\f q), (\f p',\f q')\in P\times T$ are mapped to the same point by $\sigma$ then from
	\[
		[p_1q_1,p_1q_2,p_2]=[p_1' q_1',p_1'q_2',p_2']
	\]
	we see that $p_2=p_2'$ and $p_1\f q = p_1' \f q'$. From this we will deduce that the curve $T$ must be invariant under the scaling $\f y\mapsto\zeta\f y$. Indeed, fix a generic point $\f p\in P$ and let $\f q$ vary along the curve $T$. Then there is always a corresponding point $\f q' = \frac{p_1}{p_1'}\f q$ on the curve $T$. 
	
	Fix a point $\f p \in P$ and let $\Sigma_\f p\subset\C^2\times\C^2\times\C$ be the Zariski closure of the set

	\[
		\{[\f q,\f q',\lambda]\in T\times T\times \C\mid  \f q' = \frac{p_1}{\lambda}\f q,\ [\lambda,p_2]\in P\text{ and }\f q \neq \f q' \}.
	\]
	Since $P$ does not contain a line, $\lambda$ can attain only finitely many values. If $f(x_1,x_2)=0$ is the defining equation of $P$ then these are the roots of the~polynomial $f(\lambda,p_2)\in\C[\lambda]$. Write $\{a_1,\ldots,a_k\}$ for the set of its roots and let $\xi:[\f q,\f q',\lambda]\mapsto \lambda$ be a~projection on the last coordinate. Then $\Sigma_\f p$ has a decomposition $\Sigma_{1}\cup\cdots\cup \Sigma_{k} = \xi^{-1}(a_1)\cup\cdots\cup\xi^{-1}(a_k)$. Some of $\Sigma_i$ can be empty.
	
 	The map $\sigma$ is not birational if and only if for a generic $\f p$, $\dim\Sigma_\f p=1$,
    i.e., there exists at least one $i$  such that $\Sigma_i$ is a curve. Given such an $i$ we see that for each $\f q\in T$ there exists $\f q'\in T$ that fulfills 
 	\[
 	\f q = \frac{a_i}{p_1}\f q'
 	\] 	
 	  and the curve $T$ is invariant under scaling $\f y\mapsto \frac{a_i}{p_1}\f y$. By Lemma~\ref{lem:lines}, 
 	  $\left({a_i}/{p_1}\right)^n =1$. This implies that the curve $P$ is 
      invariant under the change ofr coordinates $[x_1,x_2]\mapsto[{a_i}/{p_1}x_1,x_2]$.
 	  
 	  Conversely, given two input curves with the right symmetries, we see that $n$ points  
 	  \[
 	     ([\zeta^{-i}x_1, x_2]),[\zeta^iy_1,\zeta^i y_2])\in P\times T,\qquad  i=0,\ldots n-1
 	  \]
 	  are mapped to the same point on $S$.
\end{proof}

\begin{remark}\label{rem:real-symmetries}
	We mention that the only real symmetries correspond to  $n=2$, in which case $P$ is axially and $T$ centrally symmetric. Nevertheless, real curves $P$ and $T$  may still be invariant under complex symmetries.
\end{remark}

Let $P$ and $T$ be invariant under the cyclic group  generated by $b_n$ and $c_n$, respectively. Given $[x_1,x_2]\in P$ and $[y_1,y_2]\in T$  we see that apart from the point $[x_1 y_1,x_1y_2, x_2]$ the surface $S$ contains  all the points
\begin{equation}
	[\zeta^i\zeta^jx_1y_1,\zeta^i\zeta^jx_1y_2,x_2]\qquad\text{for } i,j=0,\ldots n-1,
\end{equation}
i.e., the surface is invariant under the action of the~group generated by $a_n:[x,y,z]\mapsto[\zeta x,\zeta y,z]$.  Hence, the cyclic group $\Z_n$ acts on all $P, T$ and $S$. 

\begin{definition}\label{def:reduced}
    Let $n$ be the largest integer such that $P$ and $T$ are invariant under the symmetries of Theorem \ref{thm:birational}. Then the quotients $P_{red}=P/\Z_n$, $T_{red}=T/\Z_n$, and $S_{red}=S/\Z_n$ are called \emph{reduced} \emph{profile}, \emph{trajectory}, and \emph{swung}, respectively. 
\end{definition}

\begin{remark}
    If there is no compatible symmetry, i.e. $n=1$, then the reduced objects are equal to the original ones.
\end{remark}
 
 \begin{example}\label{ex:Pred and Tred}
 	Let $f(x_1,x_2)=0$ be a defining equation of $P$, the action of $\Z_n$ on $\A^2_{x_1,x_2}$ is given by
    \begin{equation}
     b_n:[x_1,x_2]\mapsto[\zeta^{-1}x_1,x_2]   
    \end{equation}
    The reduced profile $P_{red}$ can be realized as the~image of $P$ under a~map $[\hat{x}_1,\hat{x}_2]=[x_1^n,x_2]$.  
    In particular, if $P$ is irreducible and not the line $x_1=0$, its defining polynomial has the form $f(x_1,x_2)=\hat{f}(x_1^n,x_2)$ and $P_{red}$ is  defined by $\hat{f}(\hat{x}_1,\hat{x}_2)$.

Analogously, let the action of $\mathbb{Z}_n$ on
$\mathbb{A}^2_{y_1,y_2}$ be given by
\[
c_n:[y_1,y_2]\mapsto[\zeta y_1,\zeta y_2].
\]
Due to symmetry, the defining polynomial of $T$
satisfies
$
g(\zeta y_1,\zeta y_2)=\zeta^k g(y_1,y_2)
$
for some integer $k$. Hence, $g^n$ can be written as
$
g^n(y_1,y_2)=
\widehat{g}(y_1^n,y_1^{n-1}y_2,\ldots,y_2^n).
$
Then $T_{\mathrm{red}}$ can be realized as a curve
in $\mathbb{A}^{n+1}$ whose ideal is the radical
of the ideal generated by
\[
\widehat{g}(Y_0,\ldots,Y_n),\qquad
Y_iY_j-Y_kY_\ell
\quad\text{for }i+j=k+\ell.
\]
	Recall that $S$ is also invariant under the action of $\Z_n$.  In particular, $a_n:[x,y,z]\mapsto[\zeta x,
	\zeta y,z]$ is the generating symmetry. Hence, we can also define the quotient $S_{red}=S/\Z_n$.
\end{example}

\begin{theorem}\label{thm:map sigma red}
	The surface $S_{red}$ is birationally equivalent to $P_{red}\times T_{red}$.
\end{theorem}	

The proof of Theorem~\ref{thm:map sigma red} follows directly from the following technical lemma.

\begin{lemma}\label{lem: technical birational map}
	Let $\varphi:X\to Y$ and $\psi:X\to Z$ be dominant rational maps such that for a generic $\f x\in X$,   $\varphi^{-1}(\varphi(\f x)) = \psi^{-1}(\psi(\f x))$, i.e, the maps have the same fibres. Then,
    $Y$ and $Z$ are birationally  equivalent.
\end{lemma}

\begin{proof}
	Let us define
	\[
		\Gamma:=\overline{
		\left\{
			[\f y,\f z]\in Y\times Z\mid\ \exists\f x\in X:\ \f y =\varphi(\f x)\text{ and }\f z = \psi(\f x) 
		\right\}
		},
	\]
	where $\overline{W}$ denotes the Zariski closure of the set $W$. For a generic $\f y\in Y$ there exists exactly one $\f z\in Z$ such that $[\f y,\f z]\in\Gamma$.  Clearly, there exists at least 
    one such pair because the maps $\varphi$ and $\psi$ are dominant.  Moreover, if $[\f y,\f z_i]\in\Gamma$  for $i=1,2$, then $\psi^{-1}(\f z_1)=\psi^{-1}(\f z_2)$.
    Therefore, $\f z_1=\f z_2$. This implies that $\Gamma$ is the graph of the~rational map $Y\to Z$.  Due to symmetry, it is also a graph of a~rational map $Z\to Y$ and the varieties $Y$ and $Z$ are birationally equivalent.
\end{proof}

\begin{proof}[Proof of Theorem~\ref{thm:map sigma red}.]
	Consider two maps $\varphi:P\times T\to P_{red}\times T_{red}$ and $\psi:P\times T\to S_{red}$.  The preimage of a point in $P_{red}\times T_{red}$ consists of $n^2$ points of the 
 form $[\zeta^{-i} x_1,x_2],[\zeta^j y_1,\zeta^j y_2]$ for $i,j = 0,\ldots,n-1$. On the other hand the second map can be factored as $P\times T\to S\to S_{red}$. The fibre of $S\to S_{red}$ can be written as $[\zeta^jx,\zeta^jy,z]$ for $j=0,\ldots,n-1$. If these are the smooth points of $S$ then each of them is generated by $n$ points on $P\times T$ and we see that a generic fibre of $\psi$ is given by $\zeta^{(j-i)}x_1,x_2,\zeta^jy_1,\zeta^jy_2$. We see that the fibres of the maps $\varphi$ and $\psi$ are the same and thus there exists a birational map $P_{red}\times T_{red}\to S_{red}$.
\end{proof}

As an immediate corollary, we have the following necessary condition on the rationality of the swung surface.

\begin{corollary}\label{cor:necessary condition}
    If a~swung surface $S$ is rational, then the curves $T_{red}$ and $P_{red}$ are rational.
\end{corollary}

\begin{proof}
    By Theorem~\ref{thm:map sigma red} there exists a map $S\to S_{red}\to P_{red}\times T_{red}$.
     Hence, the rationality of $S$ implies the
unirationality of $P_{\mathrm{red}}\times
T_{\mathrm{red}}$, and consequently the
unirationality of both curves. By L\"uroth's
theorem, both curves are rational.
\end{proof}

%Hence in what follows we will assume that both curves $P_red$ and $T_red$ are rational. To decide about rationality of the swung $S$ we will apply results from \cite{Peters}, where formulas for irregularity and plurigenera of the surface $(X\times Y)/G$, where $G$ is a group acting on curves $X$ and $Y$ are derived. In our case $G$ is the cyclic group $\Z_n$. Its action on both curves can be naturally extended to their product via

Since the group $\Z_n$ acts on both curves, the action naturally extends to $P\times T$ as
\[
  [x_1,x_2,y_1,y_2]\mapsto[\zeta^{-1}x_1,x_2,\zeta y_1,\zeta y_2].
\]
For the surface $(P\times T)/\Z_n$ we have the following.

\begin{lemma}\label{lem:quotient}
	The swung surface $S=\sigma(P\times T)$ is birationally equivalent to $(P\times T)/\Z_n$.	
\end{lemma}

\begin{proof}
	The statement is again a direct consequence of the Lemma~\ref{lem: technical birational map}.	
\end{proof}

All the previous relations can be summarized in the commutative diagram
% https://q.uiver.app/#q=WzAsNSxbMSwwLCJQXFx0aW1lcyBUIl0sWzEsMSwiUyJdLFsyLDEsIihQXFx0aW1lcyBUKS9cXG1hdGhiYntafV9uIl0sWzEsMiwiU197cmVkfSJdLFswLDIsIlBfe3JlZH1cXHRpbWVzIFRfe3JlZH0iXSxbMSwyLCJcXGNvbmciLDAseyJzdHlsZSI6eyJ0YWlsIjp7Im5hbWUiOiJhcnJvd2hlYWQifX19XSxbMCwxLCJuOjEiXSxbMCwyLCJuOjEiXSxbMSwzLCJuOjEiXSxbMCw0LCJuXjI6MSIsMl0sWzQsMywiXFxjb25nIiwwLHsic3R5bGUiOnsidGFpbCI6eyJuYW1lIjoiYXJyb3doZWFkIn19fV1d
\[
\begin{tikzcd}
	& {P\times T} & \\
	& S & {(P\times T)/\mathbb{Z}_n} \\
	{P_{red}\times T_{red}} & {S_{red}}
	\arrow[from=1-2, to=2-3,"n\text{ : }1"]
	\arrow[from=1-2, to=2-2,"n\text{ : }1"]
	\arrow[from=1-2, to=3-1,"n^2\text{ : }1"']
	\arrow[tail reversed, from=2-2, to=2-3,"\cong"]
	\arrow[from=2-2, to=3-2,"n\text{ : }1"	]
	\arrow[tail reversed, from=3-1, to=3-2,"\cong"]
\end{tikzcd}
\]

From now on, let us assume $n>1$, i.e., the map $P\times T\to S$  is a non-trivial cover.

\begin{assumpnote}
    By Corollary~\ref{cor:necessary condition} the surface $S$ can be rational only if both curves $P_{red}$ and $T_{red}$ are rational and thus we will assume this from now as well. This means that $P\to P_{red}$ and $T\to T_{red}$ are $n$-fold cyclic covers of rational curves. 
Any $n$-fold cyclic cover of a rational curve is birational to the \emph{standard cyclic cover} of the form $y^n=f(x)$, where $f$ is a polynomial. If $f(x)=(x-\alpha)^n g(x)$, then $y^n=f(x)$ is birationally equivalent to $y^n=g(x)$, with the transformation given by $[x,y]\mapsto[x,y/(x-\alpha)]$. Therefore, it can be always assumed that the   multiplicities of the roots of $f(x)$ are at most $n-1$.  The roots (counted with multiplicities) of $f$ form the branching divisor of the projection $[x,y]\mapsto x$. If $\deg f$ is not divisible by $n$ then there is one more  branching point at infinity, with multiplicity $-\deg f\mod n$. After a suitable M\"{o}bius transformation, we may assume that infinity is not a branch point, i.e., $n$ divides $\deg(f)$.
\end{assumpnote}

We now write the explicit equation for the cyclic cover:

\begin{lemma}[Equation for cyclic covers]\label{lem:Tower}
Given polynomial $f(x)=\prod(x-\alpha_i)^{m_i}$, denote by \[f(x)^{\langle n\rangle} = \prod(x-\alpha_i)^{m_i\mod{n}}.\]
Then,
\begin{enumerate}
    \item (Profile curve):
Let $\left[\frac{p_1(s)}{p_0(s)},\frac{p_2(s)}{p_0(s)}\right]$ be a proper rational parametrization of $P_{red}$ with $\gcd(p_0,p_1,p_2)=1$. Write 
        $p_i = \hat{p}_i\cdot\gcd(p_0,p_1)$, for $i=0,1$.  Then $P$ is birationally equivalent to the standard cyclic cover
        \[
           P_{cyc}=\mb{V}\left(
		  	 u^n -\hat{p}_1(s)^{\langle n\rangle}\cdot\left(\hat{p}_0^{n-1}(s)\right)^{\langle n\rangle}
		  	 \right).
        \]
    \item (Trajectory curve): 
        Let $\left[\frac{q_1(s)}{q_0(s)},\ldots,\frac{q_{n+1}(s)}{q_0(s)}\right]$ be a proper rational parametrization of $T_{red}\subset\C^{n+1}$.
    Write $q_i = \hat{q}_i\cdot\gcd(q_0,q_1)$, for $i=0,1$.  Then $T$ is birationally equivalent to the standard cyclic cover
        \[
           T_{cyc}=\mb{V}\left(
		  	 v^n -\hat{q}_1(t)^{\langle n\rangle}\cdot\left(\hat{q}_0^{n-1}(t)\right)^{\langle n\rangle}
		  	 \right).
        \]
\end{enumerate}
\end{lemma}

\begin{proof}
    $(1).$ The map $[u,s]\mapsto[u,\frac{p_2(s)}{p_0(s)}]$ is a birational map from $\mb{V}(p_0(s)u^n - p_1(s))$ to $P$. Here, the equation of the first curve can be transformed to the equation of $P_{cyc}$ because $\mb{V}(a(x) y^n - b(x))$ is birational 
    to $\mb{V}(y^n -a^{n-1}(x)b(x))$ and $\mb{V}(y^n - a(x)^n b(x))$ is birational to  $\mb{V}(y^n - b(x))$. This proves $(1)$

    The proof of $(2)$ is identical to $(1)$, except for the map $\mb{V}\left[q_{0}(t)v^n-q_1(t)\right]\to T$, which is given by
    $
		[y_1,y_2] = \left[v,\frac{q_2(t)}{q_{0}(t)v^{n-1}}\right].
	$    
    This proves the lemma.
\end{proof}

Recall that  $S\to S_{red}\cong P_{red}\times T_{red}$ is an $n$-fold cyclic cover of a rational surface. Therefore, it is also birational to a surface of the form $w^n=f(s,t)$, for some polynomial $f(x,y)$. It should be no surprise that it is closely related to the standard forms of cover of the 
generating curves.

\begin{theorem}\label{thm:tower of swung}
	Let $P_{cyc}=\mb{V}(u^n-p(s))$ and $T_{cyc}=\mb{V}(v^n-q(t))$. Then $S$ is birationally equivalent to the standard cyclic cover
	\[
		S_{cyc} = \mb{V}\left(w^n-p(s)\cdot q(t)\right).
	\]
	%The maps fit into a commutative diagram
	%\[
	%\begin{tikzcd}
	%	S & S_{cyc}\\
	%	S_{red} & \C\times\C 		
	%	\arrow[from=1-1, to=1-2,"\cong"]
	%	\arrow[from=1-1, to=2-1,""]
	%	\arrow[from=1-2, to=2-2,""']
	%	\arrow[from=2-1, to=2-2,"\cong"	]		
	%\end{tikzcd}.
	%\]
\end{theorem}

\begin{proof}
	Consider two maps $P_{cyc}\times T_{cyc}\to P\times T\to S$ and $P_{cyc}\times T_{cyc}\to\C^3$, where the last arrow in the second map is given by $[s,u,t,v]\mapsto[s,t,uv]$.  The equation of the image of latter map can be obtained by eliminating variables $u$, $v$ from the system of equations $\{w= u v,u^n=p(s),v^n=q(t)\}$, which is clearly the equation $w^n=p(s)\cdot q(t)$.
	On the other hand these two maps $P\times T\to S$ and $P\times T\to \mb{V}\left(w^n-p(s)\cdot q(t)\right)$ fulfill the conditions of Lemma~\ref{lem: technical birational map}. Indeed the fibres of the both maps are of the form $[s,\zeta^i u,t,\zeta^{-i}v]$ and thus there exists the  birational map $S\to S_{cyc}$. This proves the theorem.
\end{proof}

\begin{remark}
The standard cyclic cover $S_{\mathrm{cyc}}$ in
Theorem~3.18 can also be interpreted in terms of
universal radical parametrizations
\cite{SendraArranzSendraSendra2026}.
Indeed, consider the radical tower
$
\mathbb{C}(s,t)\subset
\mathbb{C}(s,t) (\sqrt[n]{p(s)q(t)}).
$ 
Its universal radical parametrization is
$$
(s,t)\longmapsto
\left(s,t,\sqrt[n]{p(s)q(t)}\right).
 $$
By the theory of universal radical parametrizations,
the associated radical variety is isomorphic to
the tower variety, which in this case is precisely
$S_{\mathrm{cyc}}$.
Thus, Theorem~\ref{thm:tower of swung} shows that every swung surface
under consideration is birationally equivalent to
the variety associated with a universal radical
parametrization.
\end{remark}

%-------------------------------------------------------------------------
\section{Rationality and parametrizations of cyclic covers $w^n=p(s)q(t)$}\label{sec:parametrizations}
%-------------------------------------------------------------------------

In Theorem~\ref{thm:tower of swung}  the rationality problem for swung surface was reduced to the rationality of the surface  $w^n=p(s)q(t)$, where $\deg p = d_1 n$, $\deg q= d_2 n$ and both polynomials have roots of multiplicity at most $n-1$.   Let $\ell_1$ and $\ell_2$ be the number of distinct roots of $p$ and $q$, respectively.
Notice that  $\ell_i\neq 1$ and thus we omit this case in the subsequent analysis. The goal of this section is to show how the rationality depends on $(\ell_1,\ell_2)$ and to provide  parametrizations in most of positive cases.  
%The main result is summarized in Fig.~\ref{fig:topography}.

\begin{figure}[H]
    \centering
    \begin{picture}(180,180)
        \put(0,0){\includegraphics[width=0.4\textwidth]{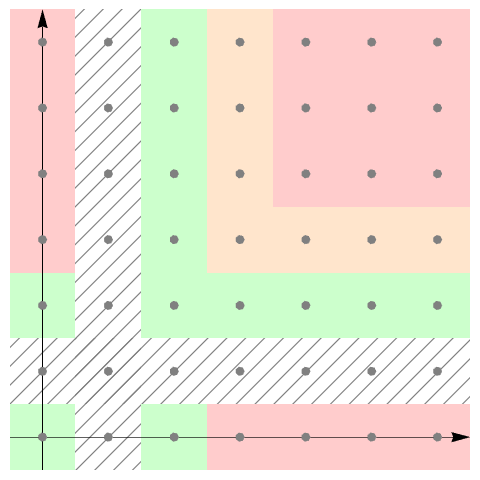}}
        \put(5,170){$\ell_2$}
        \put(170,5){$\ell_1$}
        \put(35,5){$1$}
        \put(58,5){$2$}
        \put(81,5){$3$}
        \put(104,5){$4$}
        \put(127,5){$5$}
        \put(150,5){$6$}
        \put(5,35){$1$}
        \put(5,58){$2$}
        \put(5,81){$3$}
        \put(5,104){$4$}
        \put(5,127){$5$}
        \put(5,150){$6$}
	  \end{picture}
    \caption{Rationality of swung surfaces depending on the numbers of branch points $\ell_1$ and $\ell_2$.
    	Green: rational; red: non-rational; orange: rationality depends on the branching configuration.}
	\label{fig:topography}
\end{figure}

The different cases are summarized in Fig.~\ref{fig:topography}, where the green region corresponds to rational surfaces, the red region to non-rational surfaces, and the orange region to the boundary case in which rationality depends on the particular branching configuration. The following subsections discuss these cases and provide explicit rational parametrizations
whenever possible.

\subsection{The degenerate case: $\ell_1=0$ or $\ell_2=0$}
Notice that this scenario can never arise as a surface birational to the swung. From the construction in Lemma~\ref{lem:Tower} 
it is obvious that $\ell_1,\ell_2>0$. Nevertheless, we add this case for the sake of completeness. Assume without loss of generality $\ell_2=0$, i.e., the surface under investigation has the~equation $w^n = p(s)$.

\begin{lemma}\label{lem:cyclic-rational}
     Let $P_{\mr{cyc}}$ be irreducible standard cyclic cover $y^n=\prod_{j=1}^\ell(x-a_j)^{\mu_j}$, where $n\geq2$, $\sum \mu_j=d\cdot n$, and $0<\mu_j\leq n-1$. Then $P_{\mr{cyc}}$ is rational if and only if $\ell=2$.
\end{lemma}

\begin{proof}
   Write $P$ for the normalization of the~projective closure of $P_{\mr{cyc}}$ and let $q_P:P\to\p^1$ be the corresponding projection. 
    Let $B=\sum \mu_j\alpha_j$ be the branching divisor of $q_P$ and $\mc{L}$ be a~line bundle on $\p^1$ such that $\mc{L}^{\otimes n} = \mc{O}_{\p^1}(B)$, i.e., $\mc{L}\cong\mc{O}_{\p^1}(d)$. By Corollary 3.11 from \cite{esnault1992}   it holds
    \begin{equation}\label{eq:pushOc}
		q_{P_*} \mc{O}_{P} \cong \bigoplus_{i=0}^{n-1} \mc{L}^{-i} \otimes \mc{O}_{\p^1} \left( \sum_{j \in J} \left\lfloor \frac{i \mu_j}{n} \right\rfloor \alpha_j \right).
    \end{equation}

    Proposition 5.68 from \cite{KollarMori1998} relates the dualizing sheaves $\omega_X$ and $\omega_{\p^1}$ via
    \[
        \omega_P\cong \mathcal{H}om_{\mc{O}_{\p^1}}(q_{P_*}\mc{O}_P,\omega_{\p^1}),
    \]
    where the latter has natural $\mc{O}_P$ module structure. Since $P$ and $\p^1$ are smooth curves, they have well defined canonical bundles $K_P$ and $K_{\p^1}$, which are isomorphic to the dualizing sheaves. Applying  $q_{P_*}$ to $K_P$ we obtain
    \[
    q_{P_*}K_P \cong \mathcal{H}om_{\mc{O}_{\p^1}}(q_{P_*}\mc{O}_P,K_{\p^1}),    
    \]
    now viewed as sheaves of $\mc{O}_{\p^1}$ modules. Substituting for $q_{P_*}\mc{O}_P$ from \eqref{eq:pushOc} and  $\mc{L}\cong\mc{O}_{\p^1}(d)$ and $K_P\cong\mc{O}_{\p^1}(-2)$, we arrive at
    \[
        q_{P_*}K_P\cong\bigoplus_{i=0}^{n-1}\left(\mc{O}_{\p^1}(d)^{-i} \otimes \mc{O}_{\p^1} \left( \sum_{j =1}^\ell \left\lfloor \frac{i \mu_j}{n} \right\rfloor \alpha_j \right)\right)^\vee\otimes\mc{O}_{\p^1}(-2).
    \]
    which after denoting $S(i)=\sum_{j =1}^\ell \left\lfloor \frac{i \mu_j}{n} \right\rfloor$ simplifies to
    \[
        q_{P_*}K_P=\bigoplus_{i=0}^{n-1}\mc{O}_{\p^1}\left(id-S(i)-2\right)
    \]
    The map $q_P: P\to\p^1$ is finite and therefore $H^0(P,K_P)\cong H^0(\p^1,q_{P_*}K_P)$, which allows to compute the genus of $P$ as
    \[
        g(P)=h^0(P,K_P)=\sum_{i=0}^{n-1}h^0\left(\p^1\mc{O}_{\p^1}\left(id-S(i)-2\right)\right)=\sum_{i=0}^{n-1}\max(0,i d-S(i)-1),    
    \]
    Hence the curve is rational if and only if $id-S(i)-1\leq0$ for all $i$. This is fulfilled automatically for $i=0$. If $i=1$, then $S(1)=0$ and we have $d\leq 1$. Hence, if $P$ is rational, then $\sum_{j=1}^\ell\mu_j=n$. A rational double cover ($n=2$) must then be of the form $Y^2=(x-\alpha_1)(x-\alpha_2)$, which is well known in the literature. Assume now $d=1$ and $n>2$.  For $i=n-1$ we can use $\left\lfloor \frac{(n-1) \mu_j}{n} \right\rfloor=\mu_j-\left\lceil \frac{\mu_j}{n} \right\rceil=\mu_j-1$ to obtain $(n-1)1-S(n-1)-1=\ell-2\leq 0$. It remains to show that a cover with two branching points is always rational. But after suitable transformation of $\p^1$, we can assume that one branching point is at infinity and the second one is zero and the standard cyclic cover admits the equation $y^n=x^\mu$, which is clearly rational via $t\mapsto[t^n,t^\mu]$. 
\end{proof}

\subsection{Rationality and parametrization: $\ell_1=2$ or $\ell_2=2$} \label{subsec:two-branch}
We now consider the case when one of the two cyclic covers has exactly two branch points, corresponding to the green
region in Fig.~\ref{fig:topography}. As already indicated in Lemma~\ref{lem:cyclic-rational}, such a cyclic cover is rational. We show that the corresponding swung surface is always rational, regardless of the branching structure of the other cover. Moreover, our proof is constructive and provides an explicit rational parametrization.

\begin{lemma}\label{lem:two-branch-param}
Let $S$ be a swung surface, and let
$\ell_1$ and $\ell_2$ be the numbers of branch points
of the cyclic covers associated with its profile
and trajectory, respectively. If $\ell_1=2$ or $\ell_2=2$, then $S$ is rational.
Moreover, a rational parametrization of $S$
can be explicitly constructed.
\end{lemma}

\begin{proof}
	By Theorem~\ref{thm:tower of swung}, it suffices
	to construct a rational parametrization of $S_{cyc}$.
	Without loss of generality, assume that $\ell_1=2$,
	i.e., the profile cover has exactly two branch points
	with branching data $(\mu_1,\mu_2)$.
	
	After a M\"obius transformation of the coordinate $s$
	on $\mathbb{P}^1$, these two branch points may be
	placed at $0$ and $\infty$. Hence, the corresponding
	cyclic cover can be written in the form
	\[
	u^n=s^a,\qquad \gcd(a,n)=1,
	\]
	where $a=\mu_1$ and $\mu_2\equiv -a\pmod n$.
	The condition $\gcd(a,n)=1$ follows from the
	irreducibility of the cyclic cover.
	
	Consequently, the standard cyclic cover $S_{cyc}$
	is birationally equivalent to
	$ 
	w^n=s^a q(t),
	$ 
	where no additional restriction is imposed on $q(t)$.
	
	Now, choose integers $\alpha$ and $\beta$ satisfying
	the B\'ezout identity
	$ 
	\alpha a+\beta n=1.
	$ 
	Let $r$ and $t$ be free parameters and put
	$
	s=r^n q(t)^{-\alpha},
	w=r^a q(t)^\beta.
    $	
	Indeed,
	$ 
	w^n=r^{an}q(t)^{\beta n},
	$ 
	whereas
	$ 
	s^a q(t)
	=r^{an}q(t)^{1-\alpha a}
	=r^{an}q(t)^{\beta n}.
	$
	Thus, we obtain the rational parametrization
	\[
	(r,t)\longmapsto
	\left(
	r^n q(t)^{-\alpha},
	t,
	r^a q(t)^\beta
	\right).
	\]
	This parametrization is birational,
	since the inverse parameter is given by
	$
	r=w^\alpha s^\beta.
	$ 
	
	The construction requires only a M\"obius
	transformation and the computation of a B\'ezout
	identity. Applying the inverse M\"obius transformation
	in the $s$-coordinate and composing with the
	birational equivalence from
	Theorem~\ref{thm:tower of swung}, we obtain
	a rational pa\-ra\-me\-trization of the original
	swung surface $S$.
\end{proof}

\subsection{The boundary case: $\ell_1=3$ or $\ell_2=3$}\label{subsec:three-branch}
We now turn to the boundary case, represented by the orange region in Fig.~\ref{fig:topography}, where one
of the two cyclic covers has exactly three branch points, while the other has at least three. Unlike the
two-branch-point case, rationality is no longer guaranteed and depends on the particular branching configuration.

We do not attempt a complete rationality characterization in this case. Nevertheless, we identify a family of
rational swung surfaces with $\ell_1=\ell_2=3$ and provide an explicit construction of their rational parametrizations.

\begin{lemma}\label{lem:three-branch-param}
Let $S$ be a swung surface, and let $\ell_1$ and
$\ell_2$ be the numbers of branch points of the
cyclic covers associated with its profile and
trajectory, respectively. Assume that $\ell_1=\ell_2=3$ and that the
branching data of these covers are
\[
(\mu_1,\mu_2,\mu_3)=(a,a,n-2a),
\qquad
(\nu_1,\nu_2,\nu_3)=(n-a,n-a,2a),
\]
where $0<2a<n$ and $\gcd(a,n)=1$.
Then $S$ is rational. Moreover, a rational
parametrization of $S$ can be explicitly constructed.
\end{lemma}

\begin{proof}
	By Theorem~\ref{thm:tower of swung}, it suffices
	to construct a rational parametrization of
	$S_{\mathrm{cyc}}$.
	
	After suitable M\"obius transformations of the
	coordinates $s$ and $t$, the three branch points
	of each cover may be placed at $0$, $1$, and
	$\infty$. Removing the resulting $n$-th power
	factors by birational changes of coordinates,
	the two cyclic covers take the form
	\[
	u^n=s^a(s-1)^a
	\,\,\text{and} \,\,
	v^n=t^{n-a}(t-1)^{n-a}.
	\]
	The corresponding exponents at infinity are
	$n-2a$ and $2a$, respectively.
	
	Consequently, $S_{\mathrm{cyc}}$ is birationally
	equivalent to
	\[
	w^n=
	\left(s(s-1)\right)^a
	\left(t(t-1)\right)^{n-a}.
	\]
	Put
	$ 
	A=s(s-1),  B=t(t-1).
	$ 
	Then the equation becomes
	$  
	w^n=A^aB^{n-a},
	$ 
	or equivalently,
	\[
	\left(\frac{w}{B}\right)^n
	=
	\left(\frac{A}{B}\right)^a.
	\]
	Since $\gcd(a,n)=1$, we may introduce a new
	parameter $\rho$ by setting
	\[
	\frac{A}{B}=\rho^n,
	\qquad
	w=\rho^a B.
	\]
	Indeed, choosing integers $\alpha,\beta$ such that
	$\alpha a+\beta n=1$, we obtain
	\[
	\rho=
	\left(\frac{w}{B}\right)^\alpha
	\left(\frac{A}{B}\right)^\beta.
	\]
	Thus, this substitution is birational.
	
	It remains to parametrize the conic
	$
	s(s-1)=\rho^n t(t-1).
	$
    For fixed $\rho$, this conic contains the rational
	point $(s,t)=(0,0)$. Intersecting it with the line
	$s=\lambda t$ and removing the solution $t=0$
	corresponding to the base point, we obtain
	\[
	t=\frac{\lambda-\rho^n}{\lambda^2-\rho^n},
	\qquad
	s=\frac{\lambda(\lambda-\rho^n)}
	{\lambda^2-\rho^n}.
	\]
	Moreover,
	\[
	w=\rho^a
	\frac{\lambda(1-\lambda)(\lambda-\rho^n)}
	{(\lambda^2-\rho^n)^2}.
	\]
	Hence, we obtain the rational parametrization
	\[
	(\rho,\lambda)\longmapsto
	\left(
	\frac{\lambda(\lambda-\rho^n)}
	{\lambda^2-\rho^n},
	\frac{\lambda-\rho^n}
	{\lambda^2-\rho^n},
	\rho^a
	\frac{\lambda(1-\lambda)(\lambda-\rho^n)}
	{(\lambda^2-\rho^n)^2}
	\right)
	\]
	of the standard cyclic cover.
	
	This parametrization is birational, since $\rho$
	is rationally determined by $(s,t,w)$ as above,
	and $\lambda=s/t$.
	
	Finally, applying the inverse M\"obius
	transformations in the $s$- and $t$-coordinates
	and composing with the birational equivalence
	from Theorem~\ref{thm:tower of swung}, we obtain
	a rational pa\-ra\-me\-trization of the original
	swung surface $S$.
\end{proof}

The preceding lemma provides a sufficient
condition for rationality in the boundary case,
without exhausting all possible rational
configurations. In particular, the condition
$\ell_1=\ell_2=3$ alone does not determine
rationality. As shown in
Subsection~\ref{subsec:boundary},
non-rational examples also occur in this case.

\begin{example}\label{ex:three-branch-swung}
	We illustrate Lemma~\ref{lem:three-branch-param} by a swung
	surface for which \emph{both} generating curves have positive
	genus. Let
	\[
	P=\mb{V}\bigl(x_1^3-x_2(x_2-1)\bigr),\qquad
	T=\mb{V}\bigl(y_1y_2(y_2-y_1)-1\bigr).
	\]
	The projective closures of $P$ and $T$ are smooth plane
	cubics; hence both curves have genus $1$. We begin with the compatible symmetries of
	Theorem~\ref{thm:birational}. For a primitive third root
	of unity $\zeta$, the curves are invariant under
	\[
	b_3:[x_1,x_2]\longmapsto[\zeta^{-1}x_1,x_2],
	\qquad
	c_3:[y_1,y_2]\longmapsto[\zeta y_1,\zeta y_2],
	\]
	respectively. Their maximal compatible order is $n=3$,
	so the swung map $\sigma:P\times T\to S$ is generically
	three-to-one. Using Definition~\ref{def:swung}, we have
	$
	(x,y,z)=(x_1y_1,x_1y_2,x_2)
	$
	and therefore
	\[
	xy(y-x)=x_1^3y_1y_2(y_2-y_1)=x_2(x_2-1).
	\]
	Thus the original swung surface is
	\[
	S=\mb{V}\bigl(xy(y-x)-z(z-1)\bigr).
	\]
	
	Following Example~\ref{ex:Pred and Tred},
	we determine the reduced curves explicitly. The invariant
	coordinates $X_1=x_1^3$ and $X_2=x_2$ give
	\[
	P_{red}:\quad X_1=X_2(X_2-1),
	\]
	with the proper rational parametrization
	\[
	\mathbf p(s)=\bigl(s(s-1),s\bigr).
	\]
	For the trajectory, use the invariant coordinates 
	$ 
	(Y_0,Y_1,Y_2,Y_3)
	=(y_1^3,y_1^2y_2,y_1y_2^2,y_2^3).
    $	
	With $t=y_2/y_1$, the defining equation of $T$ becomes
	$y_1^3t(t-1)=1$. Hence
	\[
	\mathbf q(t)=\left(
	\frac{1}{t(t-1)},\frac{1}{t-1},
	\frac{t}{t-1},\frac{t^2}{t-1}\right)
	\]
	is a proper rational parametrization of $T_{red}$.
	In particular, both reduced curves are rational, although
	their original counterparts have genus $1$.
	
	We next pass to the standard cyclic covers, as in
	Lemmas~\ref{lem:Tower}.
	For the profile, set $u=x_1$ and $s=x_2$ to obtain
	\[
	u^3=p(s)=s(s-1).
	\]
	For the trajectory, set $v=y_1t(t-1)$; then
	\[
	v^3=q(t)=t^2(t-1)^2.
	\]
	Each cover has three branch points, at $0$, $1$ and
	$\infty$, with branching data
	\[
	(\mu_1,\mu_2,\mu_3)=(1,1,1),\qquad
	(\nu_1,\nu_2,\nu_3)=(2,2,2).
	\]
	Thus $\ell_1=\ell_2=3$, placing the example in the orange
	region of Fig.~\ref{fig:topography}. These data satisfy
	the assumptions of Lemma~\ref{lem:three-branch-param}
	with $n=3$ and $a=1$.
	
	By Theorem~\ref{thm:tower of swung}, the associated
	standard cyclic cover is
	\[
	S_{cyc}=\mb{V}\bigl(w^3-s(s-1)t^2(t-1)^2\bigr),
	\qquad w=uv.
	\]
	Since $w=x_1y_1t(t-1)=xt(t-1)$, the birational
	correspondence with the original swung surface is
	\[
	s=z,\qquad t=\frac{y}{x},\qquad w=xt(t-1),
	\]
	with inverse
	\[
	x=\frac{w}{t(t-1)},\qquad
	y=\frac{tw}{t(t-1)},\qquad z=s.
	\]
	
	We now apply the construction in
	Lemma~\ref{lem:three-branch-param}. Writing
	\[
	A=s(s-1),\qquad B=t(t-1),
	\]
	we obtain $w^3=AB^2$, or
	\[
	\left(\frac{w}{B}\right)^3=\frac{A}{B}.
	\]
	Set $\rho=w/B$. Then
	\[
	s(s-1)=\rho^3t(t-1),\qquad w=\rho t(t-1).
	\]
	For fixed $\rho$, the first equation defines a conic
	with the rational point $(s,t)=(0,0)$. Intersecting it
	with the line $s=\lambda t$ and discarding the base point,
	we get
	\[
	t=\frac{\lambda-\rho^3}{\lambda^2-\rho^3},\qquad
	s=\frac{\lambda(\lambda-\rho^3)}{\lambda^2-\rho^3},
	\]
	and consequently
	\[
	w=\rho\,
	\frac{\lambda(1-\lambda)(\lambda-\rho^3)}
	{(\lambda^2-\rho^3)^2}.
	\]
	Thus the standard cyclic cover has the birational
	parametrization
	\[
	(\rho,\lambda)\longmapsto
	\left(
	\frac{\lambda(\lambda-\rho^3)}{\lambda^2-\rho^3},
	\frac{\lambda-\rho^3}{\lambda^2-\rho^3},
	\rho\frac{\lambda(1-\lambda)(\lambda-\rho^3)}
	{(\lambda^2-\rho^3)^2}
	\right),
	\]
	in the coordinate order $(s,t,w)$.
	
	Finally, returning from $S_{cyc}$ to $S$ yields
	$x=w/[t(t-1)]=\rho$, $y=tx$ and $z=s$. Hence the
	\emph{original} swung surface admits the rational
	parametrization    
\[
(x(\rho,\lambda),y(\rho,\lambda),z(\rho,\lambda))
=
\left(
\rho,\,
\frac{\rho(\lambda-\rho^3)}{\lambda^2-\rho^3},\,
\frac{\lambda(\lambda-\rho^3)}{\lambda^2-\rho^3}
\right).
\]
	Indeed,
	\[
	x(\rho,\lambda)y(\rho,\lambda)
	\bigl(y(\rho,\lambda)-x(\rho,\lambda)\bigr)
	=z(\rho,\lambda)\bigl(z(\rho,\lambda)-1\bigr).
	\]
	Moreover, the inverse is rational:
	$
	\rho=x,  \lambda=\frac{xz}{y}.
	$
	This gives an explicit birational parametrization of $S$,
	despite the fact that both generating curves have genus $1$.
\end{example}

\begin{figure}[htbp]
    \centering
    \begin{minipage}[t]{0.22\textwidth}
        \centering
        $P$\par\medskip
        \includegraphics[width=\linewidth,height=4cm,
            keepaspectratio]{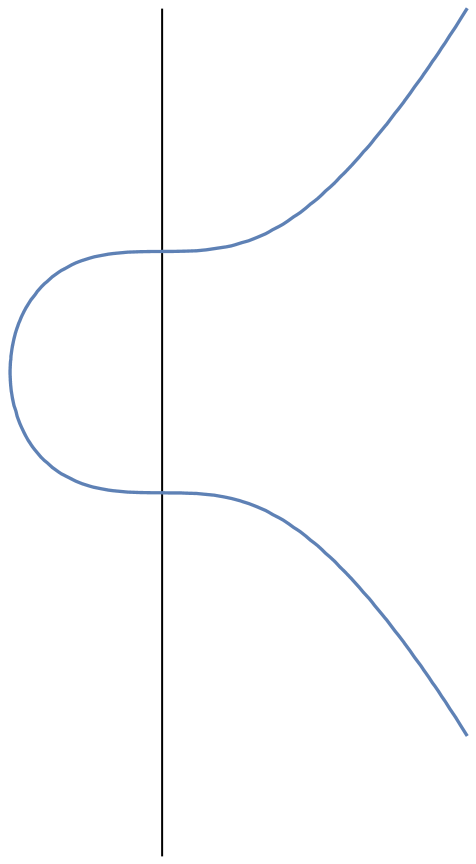}
        \par\vspace{4ex}
        $g(P)=1$
    \end{minipage}
    \hfill
    \begin{minipage}[t]{0.27\textwidth}
        \centering
        $T$\par\medskip
        \includegraphics[width=\linewidth,height=4cm,
            keepaspectratio]{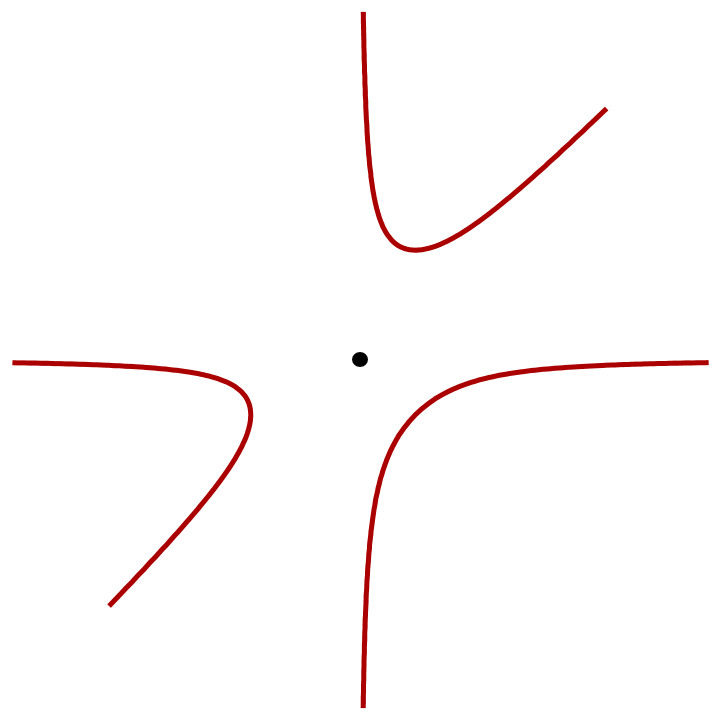}
        \par\vspace{4ex}
        $g(T)=1$
    \end{minipage}
    \hfill
    \begin{minipage}[t]{0.46\textwidth}
        \centering
        $S$\par\medskip
        
        \vspace{-1ex}\includegraphics[width=\linewidth,height=5cm,
            keepaspectratio]{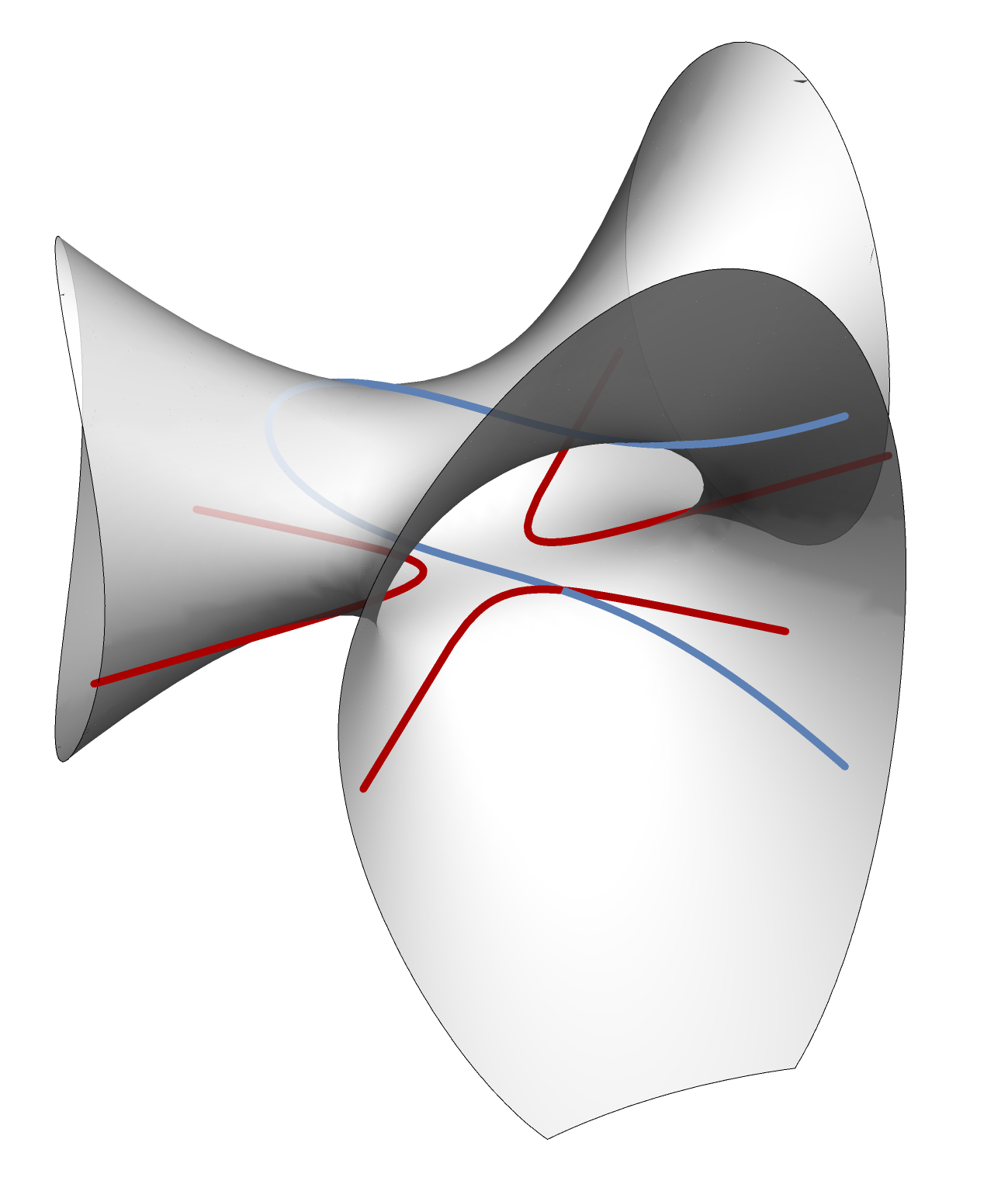}
        \par
        \textit{rational}
    \end{minipage}
    \caption{The profile curve $P$ (left),
        the trajectory curve $T$ (middle),
        and the resulting rational swung surface
        $S$ (right).
        Both generating curves have genus one.}
    \label{fig:example44}
\end{figure}

% \begin{figure}[tbh]
% \begin{center}
%     \begin{overpic}[height=0.3\textheight,grid,tics=10]{figures/swung_parametrized}
%     \end{overpic}
%     \caption{???}
%     \label{fig:swung parametrized}
% \end{center}
% \end{figure}

\subsection{The non-rational case: $\ell_1,\ell_2\geq 4$}
Finally, we consider the case when both cyclic covers have at least four branch points, corresponding to the
red region in Fig.~\ref{fig:topography}. In contrast to the previous cases, the corresponding swung surface is never rational. Proving this requires more advanced tools from algebraic geometry, in particular the study of pluricanonical forms on resolutions of cyclic quotient singularities. We develop the necessary machinery in the next section and establish the non-rationality in Theorem~\ref{thm:nonrational}.

\section{Extension of differential forms across exceptional divisors}\label{sec:extension}
In this section we study Figure \ref{fig:topography} in more details. In particular, we prove that the region in red 
consists of non-rational swung surfaces (Theorem \ref{thm:nonrational}). The idea is to observe that the 
reflexive sheaf of differential $2$-forms on the singular swung surface contains non-trivial global sections
that extend along the exceptional divisors of the minimal resolution. Since the singularities on the swung surface 
are cyclic quotient singularities (Proposition \ref{prop:sing}), 
extension of such differential forms reduce to calculating the order of this form
along the exceptional divisors (see \S \ref{sec:order-excep})

\subsection{Setup}\label{sec:se-final}
 Fix $n\ge2$ and pairwise distinct 
$\alpha_1,\ldots,\alpha_{\ell_1} \in \mb{C}$ and $\beta_1,\ldots,\beta_{\ell_2} \in \mb{C}$.
Let
\[
p(s)=\prod_{j=1}^{\ell_1}(s-\alpha_j)^{\mu_j},\qquad
q(t)=\prod_{l=1}^{\ell_2}(t-\beta_l)^{\nu_l}.
\]
where $1\le\mu_j,\nu_l<n$ for all $1 \le j \le \ell_1$ and $1 \le l \le \ell_2$. 
Denote by $P_{\mr{cyc}}$ (resp. $T_{\mr{cyc}}$) defined by the equation $u^n=p(s)$ (resp. $v^n=q(t)$).
There are natural maps:
\begin{equation}\label{eq:rat-curve}
    P_{\mr{cyc}} \to \mb{A}^1\, (\mr{resp.}\, \,  T_{\mr{cyc}} \to \mb{A}^1)\, \mbox{ defined by } (u,s) \mapsto s\, (\mr{resp.}\, (v,t) \mapsto t).
\end{equation}
The curves $P_{\mr{cyc}}$ and $T_{\mr{cyc}}$ are irreducible if and only if \[
\gcd(n,\mu_1,\ldots,\mu_{\ell_1})
=\gcd(n,\nu_1,\ldots,\nu_{\ell_2})=1.
\]
We will abuse notations and denote by 
 $P$ (resp. $T$) the  normalization of the projective closure of $P_{\mr{cyc}}$ (resp. $T_{\mr{cyc}}$).
Then, the map \eqref{eq:rat-curve} defines rational maps from $P$ (resp. $T$) to $\mb{P}^1$, 
which coincides with \eqref{eq:rat-curve} over the open subset $\wt{P}_{\mr{cyc}}$ (resp. $\wt{T}_{\mr{cyc}}$).
Since every rational map between smooth curves extend to a morphism, this induces a morphism:
\[q_P:P \to \mb{P}^1\, \mbox{ and } q_T:T \to \mb{P}^1.\]
Using the universal property of normalization, there is a natural $\Z_n$-action on $P$ and $T$ induced by 
\[\zeta.(u,s) \mapsto (\zeta u,s)\, \mbox{ and } \zeta.(v,t) \mapsto (\zeta^{-1} v,t)\, \, \mbox{ for all } (u,s) \in P_{\mr{cyc}} \, \mbox{ and }
(v,t) \in T_{\mr{cyc}}.\]
For any $c \in P$ (resp. $d \in T$) and $\zeta \in \Z_n$, we will denote by $\zeta.c$ (resp. $\zeta.d$) the induced group action 
on the point $c$ (resp. $d$).
The morphisms $q_P$ and $q_T$ are $\Z_n$-invariant. In fact, using the universal proerty of 
geometric quotients, they coincide with the natural quotient maps 
from $P$ (resp. $T$) to $P/\Z_n \cong \mb{P}^1$ (resp. $T/\Z_n \cong \mb{P}^1$).
We can then equip a diagonal action on the product $P \times T$:
\[\cdot \zeta: P \times T \to P \times T,\, \mbox{ sending } (c,d) \in P \times T\, \mbox{ to } (\zeta.c,\zeta.d).\]
Denote by $X=(P \times T)/\Z_n$. We recall that 
by Theorem~\ref{thm:tower of swung}, the quotient surface
$X=(P\times T)/\Z_n$ is birationally
equivalent to the original swung surface $S$.
Since $P$ and $T$ are smooth, $X$ is normal.
 Furthermore, by the universal property of geometric quotient (see \cite[Chapter $4$, p. $92$]{HL}) we get the following diagram: 
\[\begin{tikzcd}
P \times T \arrow[dr, "q_P \times q_T\hspace{1cm} " below] \arrow[r, "q_X" above] & X \arrow[d, dashed, "\phi"] \\
                & \mb{P}^1 \times \mb{P}^1
\end{tikzcd}\]
% Using the universal property of normalization, one can check that $X$ is the normalization of a projectivization of 
% the surface defined by $w^n=p(s)q(t)$.
% Recall from \S \ref{sec:swung-prod}, there is a natural quotient map:
% \[\phi: X \to \mb{P}^1 \times \mb{P}^1\]
If $\sum_j\mu_j=d_1n$ and $\sum_l\nu_l=d_2n$, then 
$X$ is smooth along the fibres over $\{\infty\} \times \mb{P}^1$ and $\mb{P}^1 \times \{\infty\}$,
where $\infty \in \mb{P}^1$ denotes the point $[1:0]$ (see Lemma \ref{lem:smooth} below).
So, we fix the following assumption and notations:

\begin{assumpnote}\label{note:rami}
Throughout this section we will assume that 
\begin{equation}\label{eq:assumption}
    \gcd(n,\mu_1,\ldots,\mu_{\ell_1})
=\gcd(n,\nu_1,\ldots,\nu_{\ell_2})=1,\, \sum_j\mu_j=d_1n\, \mbox{ and } \sum_j\nu_j=d_2n.
\end{equation}
Set for all $1 \le j \le \ell_1$ and $1 \le l \le \ell_2$,
\[
\begin{aligned}
g_j&=\gcd(n,\mu_j),& b_j&=n/g_j,& \mu_j'&=\mu_j/g_j,\\
h_l&=\gcd(n,\nu_l),& c_l&=n/h_l,& \nu_l'&=\nu_l/h_l.
\end{aligned}
\]
Here $b_j,c_l\ge2$ are the ramification indices. Since $\deg p$ and $\deg q$
      are divisible by $n$,
      the morphisms $q_P$ and $q_T$
      are unramified over infinity.
\end{assumpnote}

\subsection{Singularity types and resolutions}
Throughout this section we assume \eqref{eq:assumption}.
Fix positive integers $k,a, b$ with $a<k, b<k$. Let $x, y$ be the coordinates on $\mb{C}^2$. 
Suppose there is a natural $\Z_k$-action on $\mb{C}^2$, 
defined by: for a fixed root of unity $\zeta \in \Z_k$, we have 
\[\zeta.(x,y) = (\zeta^a.x,\zeta^b.y). \]
The resulting quotient singularity is denoted by $\frac{1}{k}(a,b)$.
% Since we are only interested in isolated quotient singularities we assume that $\mr{gcd}(a,k)=1$ and $\mr{gcd}(b,k)=1$.
% This implies that there exists an integer $a^{-1}<k$ such that $aa^{-1} \equiv 1 \pmod{k}$. Replacing $\zeta$ by the new root of unity 
% $\zeta':=\zeta^a$, the above action by $g$ takes $(x,y)$ to 
% $(\zeta'x,(\zeta')^{ba^{-1}}y)$. In other words, every such cyclic quotient singularity is of type $\frac{1}{k}(1,b')$.

\begin{lemma}\label{lem:smooth}
  Notations as in \S \ref{sec:se-final}.  Let $(c,d) \in P \times T$ such that $(q_P(c),q_T(d)) \not\in \{(\alpha_i,\beta_j)\}$, where $\alpha_i$ and $\beta_j$
    varies over all the roots of $p(s)$ and $q(t)$, respectively. Then, $X$ is smooth at $q_X(c,d)$.
\end{lemma}

\begin{proof}
Let $(c,d)$ be as in the lemma. Denote by $x_0:=q_X(c,d)$.
    Recall, that if the stabilizer of $(c,d)$ is the identity then we have isomorphism of germs (see \cite[p. $66$ Theorem]{mumf-abelian} or \cite[Lemma $1.14$]{herb-moduli}):
    \[(P \times T,(c,d)) \cong (X,x_0),\]
    which implies that $X$ is non-singular at $x_0$. We now prove that the stabilizer of $(c,d)$ is identity.
    Due to the symmetry of the statement, it suffices to prove in the case when $q_P(c) \not\in \{\alpha_i\}$.
    Furthermore, since $\Z_n$ acts by diagonal on $P \times T$, the stabilizer of $(c,d)$ is the intersection 
    $\mr{Stab}_{\Z_n}(c) \cap \mr{Stab}_{\Z_n}(d)$. It is therefore sufficient to show that $\mr{Stab}_{\Z_n}(c)=\{e\}$, where 
    $e \in \Z_n$ is the identity element. 
    We divide the proof into two cases:\\

    \noindent {{\bf{Case I: $c \in \wt{P}_{\mr{cyc}}$:}}} In this case, for any $e \not= \zeta \in \Z_n$, the corresponding automorphism of 
    $\wt{P}_{\mr{cyc}}$ is induced by the automorphism on $P_{\mr{cyc}}$. In particular, if $(u_0,s_0) \in P_{\mr{cyc}}$ is the image of 
    $c \in \wt{P}_{\mr{cyc}}$ in $P_{\mr{cyc}}$, then the image of $\zeta.c$ in $P_{\mr{cyc}}$ is $\zeta\cdot (u_0,s_0)=(\zeta u_0,s_0)$.
    Since this is not the same as $(u_0,s_0)$, $\zeta.c \not= c$. Therefore, $\mr{Stab}_{\Z_n}(c)=\{e\}$.

     \noindent {{\bf{Case II: $c \in P \backslash \wt{P}_{\mr{cyc}}$:}}} This implies that $q_P(c)=[1:0]$ is the point 
      at infinity. Since the cardinality of $\mr{Stab}(c)$ is equal to $n/(\# q_P^{-1}(\infty))$, it suffices to show that 
      $\# q_P^{-1}(\infty)=n$. Let $t=1/s$ be the coordinate of $\mb{P}^1$ centered at $\infty=[1:0]$. Then, the map 
      $q_P$ above $\infty$ is given by the normalization of the curve defined by (recall $\sum \mu_i=nd_1$, by assumption):
      \[u^n=\prod_{i=1}^{\ell_1} \left(\frac{1}{t}-\alpha_i\right)^{\mu_i}\, \Rightarrow t^{nd_1}u^n=\prod_{i=1}^{\ell_1} (1-t\alpha_i)^{\mu_i} \]
      Denote by $u_1:=t^{d_1}u$. The curve $P'$ defined by $u_1^n=\prod (1-t\alpha_i)^{\mu_i}$ is smooth at $t=0$ (use the 
      Jacobian criterion), hence normal.
      Moreover, this curve $P'$ agrees with $P_{\mr{cyc}}$ over $\mb{P}^1 \backslash \{0,\infty\}$.
      Since $P'$ is smooth at $t=0$, this means $P'$ agrees with $P$ over $\infty$.
      Therefore, the fibre over $\infty$ to $q_P$ are the roots of $u_1^n=1$ i.e., 
      $\#q_P^{-1}(\infty)=n$. This implies $\mr{Stab}_{\Z_n}(c)=\{e\}$. This proves the lemma.      
\end{proof}

\begin{proposition}\label{prop:sing}
    Choose $(\alpha_i,\beta_j) \in \mb{A}^1 \times \mb{A}^1$ as in \S \ref{sec:se-final}.
    Let $(c,d) \in P \times T$ such that $q_P(c)=\alpha_i$ and $q_T(d)=\beta_j$. Choose local coordinate $x$ and $y$
    on the germs $(P,c)$ and $(T,d)$, centered at $c$ and $d$, respectively. Let $b_i, c_j, \mu'_i, \nu'_j$
    be as in Notation \ref{note:rami}. Then,  
    \begin{enumerate}
        \item $\mr{ord}_x(q_P^*(s-\alpha_i))=b_i$ i.e., $q_P^*(s-\alpha_i)=\lambda x^{b_i}$ for some unit element 
        $\lambda \in \widehat{\mo}_{P,c}$,
        \item $\mr{ord}_y(q_T^*(t-\beta_j))=c_j$, i.e., $q_T^*(t-\beta_j)=\lambda y^{c_j}$ for some unit element 
        $\lambda \in \widehat{\mo}_{T,d}$,
        \item for $u \in K(P_{\mr{cyc}})=K(P)$ and $v \in K(T_{\mr{cyc}})=K(T)$, we have $\mr{ord}_x(u)=\mu'_i$ and $\mr{ord}_y(v)=\nu'_j$,
        where $K(-)$ denotes the function field of $(-)$,
        \item if $k_{ij}=\mr{gcd}(b_i,c_j)$, then there exists an analytic open neighbourhood $U \subset P \times T$
        containing $(c,d)$ stabilized by $\mb{Z}_{k_{ij}}$. Furthermore, if $x=q_X(c,d)$, then as germs $(X,x) \cong (U/\mb{Z}_{k_{ij}},0)$
        and $(X,x)$ has the singularity type  $\frac{1}{k_{ij}}(r_{ij},s_{ij})$, where 
        \[
r_{ij}\equiv(\mu_i')^{-1} \pmod{k_{ij}} \, \mbox{ and }
s_{ij}\equiv-(\nu_j')^{-1}\pmod{k_{ij}}.
\]
In particular, the singularity type of $(X,x)$ does not depend on the choice of  
$(c,d) \in q_X^{-1}(x)$.
    \end{enumerate}
\end{proposition}

\begin{proof}
    The natural morphism from $\wt{P}_{\mr{cyc}}$ to $\mb{A}^1$ induces a map on the rings:
    \begin{equation}\label{eq:nor-1}
        k[s] \to \frac{k[s,u]}{(u^n-\prod_i (s-\alpha_i)^{\mu_i})} \to \mr{Nor}\left(\frac{k[s,u]}{(u^n-\prod_i (s-\alpha_i)^{\mu_i})}\right),
    \end{equation}
    where $\mr{Nor}(-)$ denotes the normalization of $(-)$. We now localize $k[s]$ at the maximal ideal corresponding 
    to $\alpha_i$ and take the completion, which is isomorphic to $k[[s-\alpha_i]]$. Note that, $(s-\alpha_j)$ is an unit 
    in $k[[s-\alpha_i]]$ when $i \not= j$. Therefore, the base change of \eqref{eq:nor-1} under the natural map from $k[s]$
    to $k[[s-\alpha_i]]$ gives us:
    \begin{equation}\label{eq:nor-2}
        k[[s-\alpha_i]] \to \frac{k[u][[s-\alpha_i]]}{(u^n-\lambda(s-\alpha_i)^{\mu_i})} \to \mr{Nor}\left(\frac{k[u][[s-\alpha_i]]}{(u^n-\lambda(s-\alpha_i)^{\mu_i})}\right),
    \end{equation}
    where $\lambda \in k[[s-\alpha_i]]$ is an unit element. 
    We now study this last normalization. Taking normalizations, we obtain the following decomposition into irreducible components: 
    \[\frac{k[u][[s-\alpha_i]]}{(u^n-\lambda(s-\alpha_i)^{\mu_i})} \cong \prod_{\zeta \in \mb{Z}_{g_i}} \frac{k[u][[s-\alpha_i]]}{(u^{b_i}-\zeta\cdot \lambda^{1/g_i} \cdot (s-\alpha_i)^{\mu'_i})}.\]
    For each $\zeta \in \mb{Z}_{g_i}$, the normalization of $k[u][[s-\alpha_i]]/(u^{b_i}-\zeta\cdot \lambda^{1/g'} \cdot (s-\alpha_i)^{\mu'_i})$ is given by a map:
    \begin{equation}\label{eq:nor-3}
        \frac{k[u][[s-\alpha_i]]}{(u^{b_i}-\zeta\cdot \lambda^{1/g'} \cdot (s-\alpha_i)^{\mu'_i})} \to k[[x]]\, \, \mbox{ defined by }
    u \mapsto \lambda_1 x^{\mu_i'}\, \mbox{ and } (s-\alpha_i) \mapsto \lambda_2 x^{b_i},
    \end{equation}
    for some units $\lambda_1, \lambda_2 \in k$. This implies, 
    \[\mr{ord}_x(u)=\mu_i'\, \mbox{ and } \mr{ord}_x(q_P^*(s-\alpha_i))=b_i.\]
    One can perform exactly the same calculations after substituting $P_{\mr{cyc}}$ by $T_{\mr{cyc}}$ and $\alpha_i$ by $\beta_j$ to get:
    \[\mr{ord}_y(v)=\nu_j'\, \mbox{ and } \mr{ord}_y(q_T^*(t-\beta_j))=c_j,\]
    where $y$ is the local coordinate of the normalization of a branch $v^{c_j}-\zeta\cdot \lambda\cdot (t-\beta_j)^{\nu'_j}=0$ and 
     $\zeta \in \mb{Z}_{h_j}$ (as in Notation \ref{note:rami}). This proves $(1), (2)$ and $(3)$.

     We now prove $(4)$. We first show that $\mr{Stab}(c)=\mb{Z}_{b_i}$ and $\mr{Stab}(d)=\mb{Z}_{c_j}$. Indeed, the
     germ $(P,c)$ is the normalization of a branch of the form $u^{b_i}-\lambda(s-\alpha_i)^{\mu_i'}=0$, for 
     some unit element $\lambda \in k[[s-\alpha_i]]$. By the normalization map \eqref{eq:nor-3}, 
     the zero locus of $u^{b_i}-\lambda(s-\alpha_i)^{\mu_i'}$ is unibranched. Hence, the stabilizer of $c$ is the same 
     as the stabilizer of the closed point on the branch lying above $\alpha_i$. This closed point is given by 
     $\mr{Spec}(k[u]/(u^{b_i})$. The stabilizer of this point is $\mb{Z}_{b_i}$. Hence, the stabilizer of $c$ is also 
     $\mb{Z}_{b_i}$. Similarly, the stabilizer of $d$ is $\mb{Z}_{c_j}$. Since $\Z_n$ acts diagonally on $P \times T$, this implies 
     \[\mr{Stab}(c,d)=\mr{Stab}(c) \cap \mr{Stab}(d)=\mb{Z}_{b_i} \cap \mb{Z}_{c_j}=\mb{Z}_{k_{ij}}.\]
     Since $\mb{Z}_{k_{ij}}$ is finite, one can construct an analytic open subset $V \subset P \times T$ 
     containing $(c,d)$ such that $\zeta\cdot V=V$: there exists an open neighbourhood $V_1$ of $(c,d)$
     and $V_g$ of $g\cdot (c,d)$ such that $V_1 \cap V_g=\emptyset$ for every $g \in \Z_n \backslash \mb{Z}_{k_{ij}}$. Take 
     $V_2$ the intersection of all such $V_g$'s as $g$ ranges over all $g \in \Z_n \backslash \mb{Z}_{k_{ij}}$. Then, 
     \[V=\bigcap\limits_{h \in \mb{Z}_{k_{ij}}} h\cdot V_2\, \mbox{ is stable under }\mb{Z}_{k_{ij}}-\mbox{action}.\]
     Then, \cite[p. $66$, Theorem]{mumf-abelian} implies that as germs $(X,x)$ is isomorphic to $(V/\mb{Z}_{k_{ij}},x)$.
     It only remains to show the singularity type.

     Take generator $\zeta \in \mb{Z}_{k_{ij}}$. We know the action of $\zeta$ on the global/local 
     coordinate of $P$ and $T$ $u, v, x$ and $y$ are defined by:
     \[u \mapsto \zeta u,\, v \mapsto \zeta^{-1}v,\,   x \mapsto \zeta^rx\, \mbox{ and } y \mapsto \zeta^s y \, \mbox{ for some } r,s. \]
     We now calculate the $r, s$. Since $u=\lambda x^{\mu'_i}$ for some $\lambda \in k^\times$ 
     and $x$ (resp. $u$) maps to $\zeta^r x$ (resp. $\zeta u$), we have 
     \[\zeta^{r\mu'_i}=\zeta\, \Rightarrow r\mu'_i \equiv 1 \mod(k_{ij})\, \Rightarrow r \equiv (\mu'_i)^{-1} \mod(k_{ij}).\]
     Similarly, since $v=\lambda' y^{\nu'_j}$ and $y$ (resp. $v$) maps to $\zeta^s y$ (resp. $\zeta^{-1} v$), we get:
     \[\zeta^{s\nu'_j}=\zeta^{-1}\, \Rightarrow s\nu'_j \equiv -1 \mod(k_{ij})\, \Rightarrow s \equiv -(\nu'_j)^{-1} \mod(k_{ij}).\]
     This proves $(4)$ and hence the proposition.     
\end{proof}

\begin{remark}
    In the notations as in Proposition \ref{prop:sing}, $x \in X$ has a canonical singularity 
    if and only if $\mu_i'\equiv\nu_j'\pmod{k_{jl}}$. In this case, $x$ is of singularity type 
$A_{k_{jl}-1}$.  
\end{remark}

\subsection{Order along exceptional divisors}\label{sec:order-excep}
Let $(X,x_0)$ be a cyclic quotient surface singularity of type $\frac{1}{k}(r,s)$ with $\mr{gcd}(r,k)=\mr{gcd}(s,k)=1$ and 
\[\pi:\tilde{X} \to X\, \mbox{ be a minimal resolution of singularities}.\]
Since cyclic quotient singularities are toric varieties, the resolution arises as a "star subdivision" of the fans. We elaborate on this. Consider the lattice $N=\mb{Z}^2 \oplus \mb{Z}\cdot \frac{1}{k}(r,s)$. For any integer 
$0<t<k$, denote by 
$v_t:=\frac{1}{k}\left(\ov{rt},\ov{st}\right) \in N$, where $\ov{(-)}$ is taken mod $k$.
By the Hirzebruch-Jung resolution of cyclic quotient singularities (using continued fractions),
every exceptional divisor in $\tilde{X}$ corresponds to a ray passing through one of the elements $v_t$, for some $1 \le t<k$.
Of course, not all $v_t$'s give rise to exceptional divisor. 

We will now describe the order of a (pullback of a)  differential form along such an exceptional divisor.
For this, we first choose coordinates $(x,y)$ on $\mb{C}^2$. For a coordinate on the resolution on $\tilde{X}$, 
we choose adjacent rays $w_1, w_2$ (from among the exceptional rays). 
Let $e_1=(1,0)$ and  $e_2=(0,1)$ be the standard basis of $\mb{Z}^2$. 
Write $w_1:=\wt{\alpha}_1e_1+\wt{\beta}_1e_2$ and $w_2:=\wt{\alpha}_2e_1+\wt{\beta}_2e_2$, where 
$\wt{\alpha}_i, \wt{\beta}_i \in \frac{1}{k}\mb{Z}$.
The open chart associated to the two rays is
\[U:=\Spec(\mb{C}[\sigma^{\vee} \cap M]),\, \mbox{ where } \sigma=\mr{cone}(w_1,w_2)\mbox{ and } M=N^{\vee}.\]
The dual of the basis element $w_i$ is of the form $x^{\gamma_i}y^{\epsilon_i}$ such that 
\[\langle (\wt{\alpha}_i,\wt{\beta}_i),(\gamma_j,\epsilon_j)\rangle=\delta_{i,j}\, \mbox{ where $\delta_{i,j}$ is the delta function and $\langle -,- \rangle$ is the usual inner product.}\]
In particular, for $d=\wt{\alpha}_1\wt{\beta}_2-\wt{\alpha}_2\wt{\beta}_1$, we have $\gamma_1=\wt{\beta}_2/d, \gamma_2=-\wt{\beta}_1/d, \epsilon_1=-\wt{\alpha}_2/d$
and $\epsilon_2=\wt{\alpha}_1/d$.
Then, $\mb{C}[\sigma^{\vee} \cap M] \cong \mb{C}[u_1,u_2]$, where $u_i=x^{\gamma_i}y^{\epsilon_i}$ for $i=1,2$.
 The exceptional divisor $E_{w_i}$ associated to $w_i$ in this chart, is given by $u_i=0$, for $i=1, 2$. Hence, 
 \begin{equation}\label{eq:ord}
     \mr{ord}_{E_{w_i}}(u_j)=\delta_{i,j},\mbox{ which implies that } \mr{ord}_{E_{w_i}}(x)=\wt{\alpha}_i\, \mbox{ and } \mr{ord}_{E_{w_i}}(y)=\wt{\beta}_i.
 \end{equation}

\subsection{Extension criterion}
We now use the above criterion to check when $m$-tensored differential $2$-forms on $X$ extend to the resolution of 
singularities. 

\begin{notation}
    Denote by $\pi:\wt{X} \to X$ the minimal resolution of singularities. For any $x \in X_{\mr{sing}}$
a singular point, we denote by $E_x$ the reduced exceptional divisor above $x$. 
We denote by $\omega_{X}^{[m]}=i_*K_V^{\otimes m}$, the reflexive sheaf obtained by pushing forward the canonical sheaf 
$K_V$ over the non-singular locus $V$ in $X$, where $i:V \to X$ is the  natural inclusion.
\end{notation}

Since $X=(P \times T)/\Z_n$, we have 
$H^0(\omega_X^{[m]})=H^0(K_{P \times T}^{\otimes m})^{\Z_n}$ (Lemma \ref{lem:inv}). Hence, every local section of $\omega_X^{[m]}$ arises from the 
pullback of local sections of $K_P^{\otimes m}$ and that of $K_T^{\otimes m}$.

\begin{proposition}\label{prop:extend}
Fix $(\alpha_i,\beta_j)$ as in \S \ref{sec:se-final}. Let $c \in P$ and $d \in T$ such that 
$q_P(c)=\alpha_i$ and $q_T(d)=\beta_j$. Choose local coordinates $x$ (resp. $y$) on $P$ (resp. $T$) centered at 
$c$ (resp. $d$). Let $x_0:=q_X(c,d)$ and $U \subset X$ be an analytic open neighbourhood of $x_0$, not containing 
any other singular points of $X$. Let $\omega=x^{a}y^{b}(\frac{dx}{x} \wedge \frac{dy}{y})^{\otimes m} \in \Gamma(U,\omega_X^{[m]})$ be a local section of $\omega_X^{[m]}$. Then, 

    \begin{enumerate}
        \item $r_{ij}a+s_{ij}b \equiv 0 \pmod{k_{ij}}$,
        \item $\omega$ extends to the exceptional divisor $E_{x_0}$, if 
         \[\frac{1}{k_{ij}}\left((\ov{r_{ij}t})a+(\ov{s_{ij}t})b\right) \ge m, \mbox{ for all } 1 \le t<k_{ij},\]
         where $\overline{(-)}$ denotes the number $(-)$ mod $k_{ij}$. More precisely, if the above inequality is 
         satisfied then there exists          $\wt{\omega} \in \Gamma(\pi^{-1}(U),K_{\wt{X}}^{\otimes m})$
         such that $\wt{\omega}|_{\pi^{-1}(U)\backslash E_{x_0}}=\omega|_{U\backslash \{x_0\}}$.
    \end{enumerate}
\end{proposition}

\begin{proof}
By Proposition \ref{prop:sing}, the singularity type at $x_0 \in X$ is of the type $\frac{1}{k_{ij}}(r_{ij},s_{ij})$, where $r_{ij} \equiv (\mu_i)^{-1}\mod(k_{ij})$ and $s_{ij} \equiv -(\nu_j)^{-1}\mod(k_{ij})$.\\

(1) Since $\omega$ is $\mb{Z}_{k_{ij}}$-invariant, we have $\zeta \cdot \omega=\omega$ for any $\zeta \in \mb{Z}_{k_{ij}}$.
As $\zeta \cdot x=\zeta^{r_{ij}}x$ and $\zeta \cdot y=\zeta^{s_{ij}}y$, we have 
\[\zeta \cdot \omega=(\zeta\cdot x)^a(\zeta\cdot y)^b\left(\frac{d(\zeta\cdot x)}{\zeta \cdot x} \wedge \frac{d(\zeta\cdot y)}{\zeta \cdot y}\right)=\zeta^{r_{ij}a+bs_{ij}} x^ay^b\frac{dx}{x} \wedge \frac{dy}{y}=\zeta^{r_{ij}a+bs_{ij}}\omega. \]
Since $\omega$ is $\mb{Z}_{k_{ij}}$-invariant, we have $r_{ij}a+s_{ij}b \equiv 0 \pmod{k_{ij}}$. This proves $(1)$.

(2)
Cyclic quotient singularities are toric. Hence, they admit toric resolution. In particular, given the lattice $N=\mb{Z}^{\oplus 2} \oplus \frac{1}{k_{ij}}(r_{ij},s_{ij})\mb{Z}$, the minimal resolution of $X$ at $x_0$ corresponds to 
subdividing the lattice by adding rays passing through vectors of the form:
\[v_t:=\frac{1}{k_{ij}}\left(\ov{r_{ij}t},\ov{s_{ij}t}\right)\, \mbox{ for some (not necessarily all) } 1\le t <k_{ij}. \]
The resolution is obtained by gluing affine cones corresponding two adjacent rays. Exceptional divisors correspond
to rays lying in the interior of the lattice $N$.
Choose any two adjacent rays associated to elements $v_{t_1}$ and $v_{t_2}$ for some $1 \le t_1 \not= t_2< k_{ij}$.
Denote by $U_0=\Spec \mb{C}[u_1,u_2]$ 
the affine chart corresponding to the cone generated by $v_{t_1}$ and $v_{t_2}$.
In particular, by the calculation in \S \ref{sec:order-excep}, we have 
\[\mr{ord}_{E_{v_{t_i}}}(x^ay^b)=\langle (a,b),v_{t_i}\rangle,\, \, \mbox{ for } i=1,2.\]
Now, $\omega$ extends to the exceptional divisor $E_{v_{t_i}}$, if $\mr{ord}_{E_{v_{t_i}}}(\omega) \ge 0$.
To calculate the order of $\omega$, it remains to calculate the order of $\frac{dx}{x} \wedge \frac{dy}{y}$
along the exceptional divisor $E_{v_{t_i}}$. Since the exceptional divisors are defined by 
$u_i=0$, we need to change the coordiniates to $u_1, u_2$. Using the formula for the coordinate change as 
given in \S \ref{sec:order-excep}, one can check that  
\[\frac{dx}{x} \wedge \frac{dy}{y}=c \frac{du_1}{u_1} \wedge \frac{du_2}{u_2},\, \mbox{ for some } c \in k.\]
   Hence, $\mr{ord}_{E_{v_{t_i}}}\left(\frac{dx}{x} \wedge \frac{dy}{y}\right)^{\otimes m}=-m$. In particular, 
   $\mr{ord}_{E_{v_{t_i}}}(\omega)=\langle (a,b),v_{t_i}\rangle-m$. Hence, the order is non-negative is 
   equivalent to $\langle (a,b),v_{t_i}\rangle \ge m$. This proves the proposition.       
\end{proof}

\subsection{Eigenspace decomposition and rationality}\label{sec:eigen}
We now decompose the global sections of $\omega_X^{[m]}$ by eigenspace decomposition of the plurigenera 
of the curves $P$ and $T$.
The global sections of $K_P^{\otimes m}$  are contained in global sections of $K_{\wt{P}_{\mr{cyc}}}^{\otimes m}$.
Global sections of $K_{\wt{P}_{\mr{cyc}}}^{\otimes m}$ are $k$-linear 
combination of elements of the form $f(u,s)(q_P^*(ds)^{\otimes m})$, where $f(u,s)$ is a 
meromorphic function on $\wt{P}_{\mr{cyc}}$. In particular, 
$f(u,s)$ lies in the function field $K(\wt{P}_{\mr{cyc}})$ of $\wt{P}_{\mr{cyc}}$. 
Since $u^{-1}=u^{n-1}/u^n=u^{n-1}/p(s)$, we can decompose $K(\wt{P}_{\mr{cyc}})$ (and similarly $K(\wt{T}_{\mr{cyc}})$) as
(for simplicity of notation, we drop the pullback notation $q_P^*$ for functions on $\mb{A}^1$):  
\[K(\wt{P}_{\mr{cyc}})=\bigoplus_{i=0}^{n-1} u^ik(s)\, \mbox{ and }\, K(\wt{T}_{\mr{cyc}})=\bigoplus_{i=0}^{n-1} v^ik(t)\] 
where $k(-)$ denotes the fraction field of $k[-]$.

    \begin{notation}\label{note:eigen}
    Denote by   \[V_i^{(m)}:=\{u^i q_P^*(f(s) (ds)^{\otimes m}) \in H^0(K_P^{\otimes m})|\, f(s) \in k(s) \}\, \mbox{ and } \]\[W_i^{(m)}:=\{v^i q_T^*(g(t) (dt)^{\otimes m}) \in H^0(K_T^{\otimes m})|\, g(t) \in k(t) \}. \]
    It follows from before that 
             $H^0(K_P^{\otimes m})=\bigoplus_{i=0}^n V_i^{(m)}$ and $H^0(K_T^{\otimes m})=\bigoplus_{i=0}^n W_i^{(m)}$.
    Of course not all elements of the form $u^i q_P^*(f(s) (ds)^{\otimes m})$ (resp. 
    $v^i q_T^*(g(t) (dt)^{\otimes m})$) lie in $H^0(K_P^{\otimes m})$ (resp. $H^0(K_T^{\otimes m})$).
    Since $\Z_n$ acts trivially on $s$ and $t$ and acts by multiplication by $\zeta$ (resp. by $\zeta^{-1}$)
    on $u$ (resp. $v$), we observe that $V_i^{(m)}$ (resp. $W_i^{(m)}$) consists of those elements $\omega$ of $H^0(K_P^{\otimes m})$
    (resp. $H^0(K_T^{\otimes m})$) such that $\zeta\cdot \omega=\zeta^i \omega$ (resp. $\zeta\cdot \omega=\zeta^{-i} \omega$).
    Since $H^0(\omega_X^{[m]})$ consists of all $\Z_n$-invariant elements of the $H^0(K_P^{\otimes m}) \otimes H^0(K_T^{\otimes m})$, we get the 
    decomposition:
    \[H^0(\omega_X^{[m]})=\bigoplus_{i=0}^n V_i^{(m)} \otimes W_i^{(m)}.\]
    \end{notation}

The trivial eigenspace $i=0$ can be calculated using the  Chevalley-Weil formula:

\begin{theorem}[Chevalley-Weil]\label{thm:cw}
 Let $p_1,...,p_r \in \mb{P}^1$ be the branch points associated to $q_P$ and 
 $b_1,...,b_r$ be the corresponding ramification  
 indices. Then for every $m>0$, we have 
 \[H^0(P,mK_P)^{\Z_n}=H^0\left(\mb{P}^1,mK_{\mb{P}^1}+\sum_{i=1}^r \left\lfloor m\left(1-\frac{1}{b_i}\right)\right\rfloor p_i\right).\]
\end{theorem}

\begin{proof}
    See \cite[Theorem $3.1$]{candelori} or \cite{chevalley-weil} for a proof.
\end{proof}

\begin{lemma}\label{lem:inv}
    We have the equality $H^0\left(\omega_X^{[i]}\right)=H^0(K_{P \times T}^{\otimes i})^{\Z_n}$.
\end{lemma}

\begin{proof}
    Denote by $\Sigma \subseteq P \times T$ consisting of all points $(c,d) \in P \times T$ such that 
    for some $1 \not= \zeta \in \Z_n$, $\zeta\cdot (c,d) = (c,d)$.
    Recall locally, if $c=(c_1,c_2)$ and $d=(d_1,d_2)$, then 
    \[\zeta\cdot ((c_1,c_2),(d_1,d_2))=((\zeta c_1,c_2),(\zeta^{-1} d_1, d_2)).\]
    Since $\Z_n$ acts by diagonal, for any $\zeta \in \Z_n$,
    \[\mr{Fix}(\zeta)=\mr{Fix}(\zeta|_P) \times  \mr{Fix}(\zeta|_T).\]
  Since $\mr{Fix}(\zeta|_P)$ and $\mr{Fix}(\zeta|_T)$ are a finite set of points (by assumption), 
  $\Sigma=\bigcup\limits_{\substack{\zeta\in\Z_n\\ \zeta\neq 1}} \mr{Fix}(\zeta)$
 
is a set of points in $P \times T$. 
    Denote by $U:=X \backslash q_X(\Sigma)$ and $V:=(P \times T) \backslash \Sigma $. 
    Note that, $U \subseteq X_{\mr{reg}}$. 
 In particular,
    \begin{equation}\label{eq:torsor}
      V  \to U\, \mbox{ is an \'{e}tale $\Z_n$-torsor}.
    \end{equation}
    Since $\Sigma$ is of codimension $2$ in $P \times T$, $q_X(\Sigma)$ is of codimension $2$ in $X$. 
    Furthermore, since \eqref{eq:torsor} is $\Z_n$-torsor, $H^0(U,\omega_X^{[i]})=H^0(V,K_{P \times T}^{\otimes i})^{\Z_n}$.
    Since sections of reflexive sheaves are uniquely determined by their restriction to complement of codimension $2$ 
    subsets (\cite[Proposition $1.6$]{stabhar}), we conclude:
    \[H^0(X,\omega_X^{[i]})=H^0(U,\omega_X^{[i]})=H^0(V,K_{P \times T}^{\otimes i})^{\Z_n}=H^0(P \times T,K_{P \times T}^{\otimes i})^{\Z_n}.\]
    This proves the lemma.
\end{proof}

    Using this we obtain a second (non-constructive) proof of Lemma \ref{lem:two-branch-param}:
    \begin{theorem}\label{thm:rational-two-branch}
    Notations as in \S \ref{sec:se-final}.
        Suppose that $\ell_1<3$ or $\ell_2<3$. Then $\ell_1=2$ or $\ell_2=2$. Moreover 
        $X$, and hence the associated swung surface $S$ is rational.
    \end{theorem}

    \begin{proof}
        Let $\pi:\wt{X} \to X$ be the minimal resolution of $X$. By Castelnuovo's criterion, it suffices
        to show that:
        \[H^1\left(\mo_{\wt{X}}\right)=0\, \mbox{ and }\, H^0\left(K_{\wt{X}}^{\otimes 2}\right)=0.\]
        Since cyclic quotient surface singularities are rational,
using the Leray spectral sequence we have:
$H^1(\mo_{\wt{X}})=H^1(\pi_*\mo_{\wt{X}})=H^1(\mo_X)$. 
Then, the K\"{u}nneth decomposition implies that:
\[H^1(\mo_X)=H^1(\mo_{P \times T})^{\Z_n}=\left(H^1(\mo_P) \oplus H^1(\mo_T)\right)^{\Z_n}=H^1(\mo_{\mb{P}^1}) \oplus H^1(\mo_{\mb{P}^1})=0,\]
where the last equality follows from the fact that the quotient of $P$ and $T$ is $\mb{P}^1$.
Therefore, $H^1(\mo_{\wt{X}})=0$. We now show that $H^0\left(K_{\wt{X}}^{\otimes 2}\right)=0$.

It suffices to show that $H^0\left(\omega_X^{[2]}\right)=0$. Indeed,  $\omega_X^{[2]}$ is a reflexive sheaf (see \cite[Proposition $1.6$]{stabhar}) implies that  
    \[0=H^0\left(\omega_X^{[2]}\right)=H^0\left(X_{\mr{reg}},\omega_{X_{\mr{reg}}}^{[2]}\right)=H^0(X_{\mr{reg}},2K_Y) \supseteq
    H^0(Y,2K_Y).\]
    where the second equality follows from the fact that $Y$ is isomorphic to $X$ over the regular locus $X_{\mr{reg}}$. 
    This proves the claim. We now prove that $H^0\left(\omega_X^{[2]}\right)=0$.

    Without loss of generality, we assume that $\ell_1<3$.  Let $p_1,...,p_{\ell_1} \in \mb{P}^1$ 
    be the set of distinct branch points associated to $q_P$.
    Then, the Riemann-Hurwitz formula implies that 
    \[2g(P)-2=n(-2)+\sum_{i=1}^{\ell_1} \left(\sum_{q \in q_P^{-1}(p_i)} (e_q-1)\right),\, \mbox{ where $e_q$ is the ramification index of $q$}.  \]
    Since this is a Galois covering of degree $n$, we have 
    $n=r_i\cdot b_i$, where $r_i$ is the number of point in the fibre $q_P^{-1}(p_i)$
    and $b_i$ is the ramification index. Then, for all $i$, we have 
    \[\sum_{q \in q_P^{-1}(p_i)}(e_q-1)=\sum_{q \in q_P^{-1}(p_i)}(b_i-1)=r_i(b_i-1)=n-r_i,\]
    where the first equality is by the definition of ramification indices.
    Then, 
    \[2g(P)-2=-2n+\sum_{i=1}^{\ell_1} (n-r_i).\]
    Since $g(P) \ge 0$ and $n>1$, this implies $\ell_1>1$. If $\ell_1=2$, then 
    \[2g(P)-2=-2n+2n-r_1-r_2=-r_1-r_2.\]
    Since $r_1, r_2 \ge 1$ and $g(P) \ge 0$, this implies $r_1=1=r_2$ and $g(P)=0$ i.e.,  $P \cong \mb{P}^1$.  Hence, 
    \[H^0(2K_P)=H^0(\mo_{\mb{P}^1}(-4))=0\Rightarrow \dim V_i^{(2)}=0, \, \mbox{ for all } i \ge 0\, \Rightarrow H^0\left(\omega_X^{[2]}\right)=0.\]
  This proves the theorem.
    \end{proof}

\subsection{Non-rational case} 
We use Notation \ref{note:eigen}. The goal of this subsection is to show that if the number of 
distinct factors of $p(s)$ and $q(t)$ are both at least $4$, then the resulting swung surface is non-rational.
We prove this by calculating a lower bound for the second plurigenera of the minimal resolution of $X$.
It suffices to calculate in the case when $m=2$. In particular, we prove:

\begin{theorem}\label{thm:nonrational}
Notations as above. 
    If $\ell_1, \ell_2 \ge 4$, then \[h^0(K_{\tilde{X}}^{\otimes 2}) \ge \dim\left(V_0^{(2)} \otimes W_0^{(2)}\right)=(\ell_1-3)(\ell_2-3).\]
     In particular, if $\ell_1, \ell_2 \ge 4$, then $X$ cannot be rational. 
\end{theorem}

\begin{proof}
 Let $u^i q_P^*(f(s) (ds)^{\otimes m})$ be a global section of $K_P^{\otimes m}$.
 Choose a point $c \in P$ such that $q_P(c)=\alpha_j$, a root of $p(s)$ as in \S \ref{sec:se-final}.
 Let $x$ be a local coordinate on $P$ centered at $c$.
 Then by Proposition \ref{prop:sing},    we have $\mr{ord}_x(u)=\mu'_j$ and $q_P^*(s-\alpha_j)=\lambda x^{b_j}$
 for some unit $\lambda \in \widehat{\mo}_{P,c}$.
    Therefore, 
    \[\mr{ord}_x(q_P^*(f(s)))=b_j\mr{ord}_{\alpha_j}(f(s))\, \mbox{ and } \mr{ord}_x(q_P^*(ds))=b_j-1.\]
 Since $u^i q_P^*(f(s) (ds)^{\otimes m})$ is a global section, the order (as a section of the line bundle 
 $K_X^{\otimes m}$) of this form at every point on $P$ is non-negative i.e.,
    \begin{equation}\label{eq:order-nonneg}
    \mr{ord}_x(u^i q_P^*(f(s) (ds)^{\otimes m}))=\mr{ord}_x(u^i)+\mr{ord}_x(q_P^*(f(s)))+m\cdot \mr{ord}_x(q_P^*(ds))=
    \end{equation}
    \[=i\mu'_j+b_j\mr{ord}_{\alpha_j}(f(s))+m(b_j-1) \ge 0.\]
    This implies,
    \[\mr{ord}_{\alpha_j}(f(s)) \ge \left\lceil \frac{m-i\mu'_j}{b_j}\right\rceil-m.\]
    If $i=0$, then $\mr{ord}_{\alpha_j}(f(s)) \ge 1-m$ for all $1 \le j \le \ell_1$. 
    Since $\alpha_j$ was arbitrary and the right hand side 
    does not depend on $\alpha_j$, this implies that 
    \[\mr{ord}_{\alpha_j}(f(s)) \ge 1-m,\, \mbox{ for all roots } \alpha_j \mbox{ of $p(s)$}.\]
    Similarly,  if $q_T^*(g(t) \otimes (dt)^{\otimes m})$ is a global section of $K_T^{\otimes m}$, then  
    \[\mr{ord}_{\beta_l}(g(t)) \ge 1-m,\, \mbox{ for all roots } \beta_l \mbox{ of $q(t)$}.\]
    Let $\omega \in H^0(\omega_X^{[m]})$ be a global section corresponding to $q_P^*(f(s)(ds)^{\otimes m}) \otimes 
    q_T^*(g(t)(dt)^{\otimes m})$.
    We claim that if $i=0$ and $m=2$, then $\omega$ extends naturally to a global section of $H^0(K_{\wt{X}}^{\otimes m})$.
    Indeed, let $c \in P$ and $d \in T$ be such that $q_P(c)=\alpha_j$ and 
    $q_T(d)=\beta_l$ for some roots $\alpha_j, \beta_l$ of $p(s)$ and $q(t)$, respectively.
    Let 
     $x$ (resp. $y$) be the local coordinate on $P$ (resp. $T$) centered at $c$ (resp. $d$).
     By the calculations above, $\omega$ is locally of the form (on 
    an open analytic neighbourhhod of $(c,d)$):
    \[\omega=x^A y^B \left(\frac{dx}{x} \wedge \frac{dy}{y}\right)^{\otimes m},\] 
    where $A = \mr{ord}_x(q_P^*(f(s)(ds)^{\otimes m})+m \ge b_j(1-m)+m(b_j-1)+m=b_j$, 
    and similarly $B \ge c_l$ (here we use $i=0$). 

Let $x_0=q_X(c,d)$ and $E_{x_0} \subseteq \wt{X}$ be the exceptional divisor above $x_0$.
Denote by  \[N=\mb{Z}^{\oplus 2} \oplus \frac{1}{k_{jl}}(r_{jl},s_{jl})\mb{Z}\] 
the lattice corresponding to the germ of the singularity $(X,x_0)$ i.e., for $\sigma=\mr{Cone}(e_1,e_2)$, 
$e_1:=(1,0)$, $e_2:=(0,1)$ and $M=N^{\vee}$, the germ $(X,x_0)$ is isomorphic to the germ of 
$U_\sigma:=\mr{Spec}\, \mb{C}[\sigma^{\vee} \cap M]$ at the origin.
The resolution of $(U_\sigma,0)$ is obtained by subdividing the lattice $N$ along additional rays passing through 
elements of the form:
    \[v_t:=\frac{1}{k_{jl}}\left(\overline{r_{jl}t},\overline{s_{jl}t}\right)\]
    for some (not necessarily all) $1 \le t < k_{jl}$. 
    Such $v_t$'s correspond to exceptional divisors as explained in \S \ref{sec:order-excep}.
    Since $k_{jl}=\mr{gcd}(b_j,c_l)$, we have 
    \[\langle v_t,(A,B)\rangle=\frac{1}{k_{ij}}(Ar_{jl}t+Bs_{jl}t) \ge \frac{1}{k_{jl}}(b_jr_{jl}t+c_ls_{jl}t) \ge 2.\]
    Then, Proposition \ref{prop:extend} implies that if $m=2$, then 
    $\omega$ extends along the exceptional divisor $E_{x_0}$.
    Since $\alpha_j, \beta_l$ and $c,d$ were chosen arbitrarily, this implies that such $\omega$ extends to all of $\wt{X}$. This proves the claim.
    
Combining Lemma \ref{lem:smooth} and Proposition \ref{prop:sing}, the number of branch points on $\mb{P}^1$
associated to the finite map $q_P$ (resp. $q_T$) is $\ell_1$ (resp. $\ell_2$).
By the 
Chevalley-Weil formula  (Theorem   \ref{thm:cw}), this implies 
\[\dim V_0^{(2)}=H^0(K_P^{\otimes 2})^{\Z_n}=H^0(\mo_{\mb{P}^1}(\ell_1-4))=\ell_1-3\] { and }
\[ \dim W_0^{(2)}=H^0(K_T^{\otimes 2})^{\Z_n}=H^0(\mo_{\mb{P}^1}(\ell_2-4))=\ell_2-3.\]
 Since  every element of $V_0^{(2)} \otimes W_0^{(2)}$ extends over all of $\wt{X}$ (by the claim above), we have 
     \[h^0(K_{\wt{X}}^{\otimes m}) \ge \dim(V_0 \otimes W_0) = (\ell_1-3)(\ell_2-3).\]
    Therefore, if $\ell_1, \ell_2 \ge 4$, then $h^0(K_{\tilde{X}}^{\otimes m}) >0$. Hence, $\tilde{X}$ cannot be rational.
    This proves the theorem.   
\end{proof}

\subsection{Boundary example}\label{subsec:boundary}
The orange region in Fig. \ref{fig:topography} contains both rational as well as non-rational swung surfaces.
Denote by $p(s):=s(s-1)(s-2)$.
Let $E$ be the projective model of the curve defined by $u^3=p(s)$ i.e., $E$ is the 
normalization of the projectivization of the curve. Then, the map
\[q_E:E \to \mb{P}^1\, \mbox{ induced by } (u,s) \mapsto s\]
is of degree $3$. The curve $E$ has exactly $3$ fixed points, lying over $s \in \{0,1,2\}$.
In particular, $q_E$ is totally ramified over $s \in \{0,1,2\}$ and unramified everywhere else (because 
$\deg(p(s))=3$). Then, by the Riemann-Hurwitz formula, the genus $g(E)=1$.

Let $X$ (resp. $W$) be the projective model of the surface defined by 
$w^3=p(s)p(t)$ (resp. $w^3=p(s)^2p(t)$). Since $p(s)$ has three distinct roots, both $X$ and $W$
lie  in the orange region of Fig. \ref{fig:topography}. 
However, we will observe that $X$ is not rational, but $W$ is rational.

We first show that $W$ is rational. Note that, 
\[W \cong E \times E/ \mb{Z}_3,\, \mbox{ where } \zeta\cdot (u,v)=(\zeta\cdot u,\zeta\cdot v)\]
and $(u, v)$ are the local coordinates  on $E \times E$. 
Then, the natural quotient map:
\[q_W: E \times E \to W\, \mbox{ is of degree $3$ and \'{e}tale outside the $9$ fixed points.}\]
Hence, the associated ramification divisor is zero. Since $E$ is an elliptic curve, this implies:
\[\mo_{E \times E} = K_{E \times E} = q_W^*K_W\]
as Weil divisors, where $q_W^*K_W$ is the closure of the divisor of the pullback of 
the canonical divisor on the regular locus of $W$. Since the degree of $q_W$ is $3$, the projection formula
implies that 
\[0=q_{W_*}q_W^*K_W = 3K_W. \]
Since $W$ is singular with non-Du-Val singularities (i.e., singularity type $\frac{1}{3}(1,1)$), 
\cite[Proposition $3.3$]{zhang-2002} implies that $W$ is rational.

We now prove that $X$ is not rational. 
Homogenizing $p(s)$ and $p(t)$, $p(s)p(t)$ defines a section $s_0 \in H^0(\mo_{\mb{P}^1 \times \mb{P}^1}(1,1)^{\otimes 3})$. In particular, $s_0$ defines a natural map:
\[\phi_X:\, X \to \mb{P}^1 \times \mb{P}^1 \, \, \mbox{i.e., }\, \left(\phi_{X}\right)_*\mo_X \cong 
\mo_{\mb{P}^1 \times \mb{P}^1} \oplus \mo_{\mb{P}^1 \times \mb{P}^1}(-1,-1) \oplus \mo_{\mb{P}^1 \times \mb{P}^1}(-2,-2).\]
Note that, $X$ has exactly $9$ singular points of type $\frac{1}{3}(1,2)$ i.e., $X$ has only Du-Val singularities.
Then, \cite[Proposition $0.2.12$]{liedtke-2025} implies that the dualizing sheaf of $X$ satisfies:
\[\omega_X \cong \phi_X^*\left(K_{\mb{P}^1 \times \mb{P}^1} \otimes \mo_{\mb{P}^1 \times \mb{P}^1}(2,2)\right) \cong \phi_X^*\left(\mo_{\mb{P}^1 \times \mb{P}^1}(-2,-2)\otimes \mo_{\mb{P}^1 \times \mb{P}^1}(2,2)\right) \cong \mo_X. \]
Let $\pi:Y \to X$ be the minimal resolution of $X$. Since Du-Val singularities are rational, we have
\[H^1(\mo_Y)=H^1(\mo_X)=H^1(\mo_{\mb{P}^1 \times \mb{P}^1} \oplus \mo_{\mb{P}^1 \times \mb{P}^1}(-1,-1) \oplus \mo_{\mb{P}^1 \times \mb{P}^1}(-2,-2))=0.\]
Furthermore, since $\pi$ is a crepant resolution, $K_Y \cong \pi^*K_X \cong \mo_Y$. Therefore, $Y$
is a K3 surface. In particular, $X$ is not rational (geometric genus of K3-surfaces is one).

\section*{AI declaration} The authors used Claude (Anthropic) to help identify relevant literature and to check the manuscript for typographical errors. All suggested references were independently verified and read by the authors, and the selection of works cited is the authors' own. No AI tools were used to generate mathematical content or proofs. The authors assume responsibility for all content.

\end{document}